\documentclass[11pt,letterpaper]{article}
\usepackage[margin=1.1in,headheight=14pt]{geometry}
\usepackage[T1]{fontenc}
\usepackage{amsmath,amssymb,amsthm,mathtools,mathpazo,microtype}
\usepackage[numbers,sort&compress]{natbib}
\usepackage[hidelinks,pdfencoding=auto]{hyperref}
\usepackage{graphicx}
\usepackage{framed}
\usepackage{fancyhdr}
\theoremstyle{plain}
\newtheorem{theorem}{Theorem}[section]
\newtheorem{proposition}[theorem]{Proposition}
\newtheorem{lemma}[theorem]{Lemma}
\newtheorem{corollary}[theorem]{Corollary}
\newtheoremstyle{boxedhyp}{0pt}{0pt}{\normalfont}{}{\bfseries}{.}{.5em}{}
\theoremstyle{boxedhyp}
\newtheorem{hypothesis}[theorem]{Hypothesis}
\theoremstyle{remark}
\newtheorem{remark}[theorem]{Remark}
\numberwithin{equation}{section}
\newcommand{\lean}[2][Criterion]{\texttt{\detokenize{#2}}}
\allowdisplaybreaks[2]
\hypersetup{pdftitle={An Arithmetic Criterion for the Riemann Hypothesis},pdfauthor={Jimmie Adriazola}}
\title{\bfseries An Arithmetic Criterion for the Riemann Hypothesis}
\author{Jimmie Adriazola$^{1,2}$\thanks{\texttt{jimmie.adriazola@asu.edu}}\\[6pt]
\small $^1$School of Mathematical and Statistical Sciences, Arizona State University,\\[-2pt]
\small Tempe, AZ 85287, USA\\[3pt]
\small $^2$Simon A. Levin Mathematical, Computational and Modeling Sciences Center,\\[-2pt]
\small Arizona State University, Tempe, AZ 85287, USA}

\date{\small December 11, 2026}
\begin{document}
\maketitle
\begin{abstract}
The Riemann hypothesis states that every nontrivial zero of the Riemann zeta function has real part one half. Von Koch showed in 1901 that the hypothesis holds exactly when the count of primes stays within about a square root of its expected value, and in 1905 Landau showed that a one-sided bound on a smoothed version of that count suffices. Levent Alp\"oge, along these lines, proved the hypothesis for Dirichlet $L$-functions entirely in Lean, and Michael Rubinstein's account of his argument for the zeta function derives the one-sided bound from a weighted sum over prime powers, averaged over all cyclic shifts of its weights on whole intervals. We show that a bound on the weighted sum at a single shift, at sample points whose gaps grow more slowly than the points themselves, already proves the Riemann hypothesis. We check every numbered result of the paper in Lean, leaving a proof of the bound on the weighted sum at one shift from Alp\"oge's theta lifts as the next step toward understanding his proof of the Riemann hypothesis.
\end{abstract}
\section{Introduction}\label{sec:intro}

In 1859, Riemann studied the zeta function
\[
 \zeta(s)=\sum_{n\ge1}\frac{1}{n^s}=\prod_{p}\frac{1}{1-p^{-s}}
 \qquad(\operatorname{Re}s>1),
\]
whose product over the primes $p$ goes back to Euler. Riemann showed that the zeros of $\zeta$ govern the distribution of the primes and conjectured that every nontrivial zero has real part $1/2$~\citep{riemann1859}. In the early 1900s von Koch and Landau showed that to prove this conjecture, now called the Riemann hypothesis, it suffices to show that an integral of Chebyshev's function satisfies a particular upper bound~\citep{vonkoch1901,landau1905}. By bounding the smoothed sums in which a Dirichlet character weights each prime power, through an arithmetic construction built from chains of theta lifts, Levent Alp\"oge proved the generalized Riemann hypothesis for Dirichlet $L$-functions~\citep{alpoge-archive}. In Michael Rubinstein's account of Alp\"oge's argument specialized to the zeta function~\citep{rubinstein-zeta}, the theta-lift construction gives what we call \emph{Alp\"oge's inequality} at each translate of a set that the construction chooses in a finite cyclic group~\citep[(II.18)]{rubinstein-zeta}. Rubinstein averages both sides of Alp\"oge's inequality over all translates to obtain an upper bound for a smoothed sum over the primes, which proves the Riemann hypothesis.

We show that Alp\"oge's inequality at one translate, at values of the cutoff $x$ in $[Y,Y^{3/2}]$ spaced at most $Kx^{1-\kappa}$ apart, for fixed $K>0$, $0<\kappa<1$ and arbitrarily large real $Y$, already proves the Riemann hypothesis. Alp\"oge's theta-lift construction is the part of his proof that needs the most machinery, and a bound at one translate on these spaced values of $x$ is a weaker statement for any construction to deliver than an average over all translates on whole intervals. In Section~\ref{sec:weights}, we spread the indices of the weights evenly over the cyclic group, and with that choice a single translate behaves like Rubinstein's average over all translates.

\begin{figure}[!htb]
\centering
\includegraphics{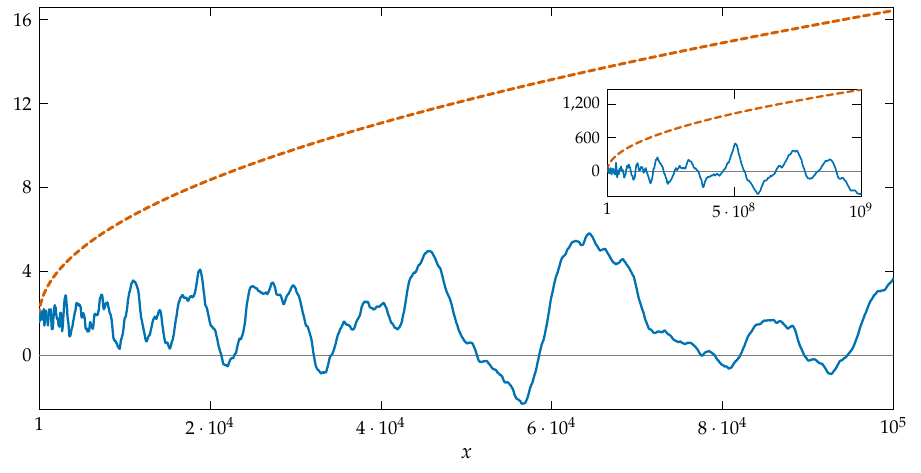}
\caption{The function $G$ of Equation~\eqref{eq:prime-sum} (solid blue), computed from the primes for $1\le x\le10^{5}$, and von Koch's bound~\citep{vonkoch1901} $\log2\pi+c_0\sqrt x$ of Equation~\eqref{eq:G-RH-bound}, with $c_0=2+\gamma-\log4\pi$ (dashed orange). The inset shows $1\le x\le10^{9}$. If $G$ stays below the dashed curve for all $x>1$, the Riemann hypothesis holds.}
\label{fig:G}
\end{figure}

To state the criterion of von Koch and Landau precisely, let $\Lambda$ be the von Mangoldt function, so that $\Lambda(p^j)=\log p$ for primes $p$ and integers $j\ge1$, and $\Lambda(n)=0$ otherwise, and let $\psi(t)=\sum_{n\le t}\Lambda(n)$ be Chebyshev's function. The integral of $\psi$ in the criterion of von Koch and Landau is a smoothed sum over prime powers,
\[
 x\int_1^x\frac{\psi(t)}{t^2}\,dt=\sum_{n\le x}\Lambda(n)\left(\frac{x}{n}-1\right)
 \qquad(x\ge1).
\]
The prime number theorem~\citep{hadamard1896,delavalleepoussin1896}, in the forms $\psi(x)=x+o(x)$ and
\[
 \sum_{n\le x}\frac{\Lambda(n)}{n}=\log x-\gamma+o(1),
\]
with $\gamma$ denoting Euler's constant, gives
\[
 x\int_1^x\frac{\psi(t)}{t^2}\,dt
 =x\sum_{n\le x}\frac{\Lambda(n)}{n}-\psi(x)
 =x\log x-(1+\gamma)x+o(x).
\]
Subtracting the main term $x\log x-(1+\gamma)x$ gives the smoothed prime sum
\begin{equation}\label{eq:prime-sum}
 G(x)=\sum_{n\le x}\Lambda(n)\left(\frac{x}{n}-1\right)
             -x\log x+(1+\gamma)x
 \qquad(x\ge1).
\end{equation}
The work of von Koch~\citep{vonkoch1901} and Landau~\citep{landau1905} shows that if
\[
 G(x)\le\log2\pi+c_0\sqrt x\qquad(x>1),
\]
with $c_0=2+\gamma-\log4\pi$, then the Riemann hypothesis holds. Figure~\ref{fig:G} shows $G$ for $x\le10^{5}$, and for $x\le10^{9}$ in its inset, computed from the primes, together with von Koch's bound $\log2\pi+c_0\sqrt x$.

In fact, a bound on $G$ over long windows already suffices for the criterion of von Koch and Landau. Indeed, following Kaczorowski and Pintz~\citep[(1.7)--(1.8)]{kaczorowski-pintz}, if $G(x)\le Cx^\theta$ for $x\in[Y,Y^{3/2}]$, for a constant $C>0$, an exponent $1/2\le\theta<1$ and arbitrarily large real $Y$, a condition we call the window bound, then $\zeta$ does not have zeros with real part greater than $\theta$. Since the theorems of Kaczorowski and Pintz count sign changes for a general class of functions, in Section~\ref{sec:criterion} we write out the argument for $G$ in the one-sided form we need, with each step matching our Lean proof.

Moreover, Lemma~\ref{lem:sparse-sampling} below shows that the window bound suffices at the points of a mesh, by which we mean a finite set of points in $[Y,Y^{3/2}]$ with a gap of at most $Kx^{1-\kappa}$ after each point $x$, for fixed $K>0$ and $0<\kappa<1$. Between consecutive mesh points, a gap of length $Kx^{1-\kappa}$ makes the change in $G$ smaller by a factor $x^{\kappa}$ than across a gap of length $x$, and this lets a bound at the mesh points control $G$ across the whole window. In each window, Alp\"oge's construction chooses a mesh and gives such a bound at its points.

To state Alp\"oge's inequality, let $q,d$ be two auxiliary primes, let $\chi_{-q}$ and $\chi_{-d}$ be the quadratic characters of $\mathbb Q(\sqrt{-q})$ and $\mathbb Q(\sqrt{-d})$, let $\chi_{-q}\chi_{-d}$ be the product character $n\mapsto\chi_{-q}(n)\chi_{-d}(n)$, and for a nonprincipal Dirichlet character $\eta$ let
\[
 L(s,\eta)=\sum_{n\ge1}\frac{\eta(n)}{n^s}\qquad(\operatorname{Re}s>1)
\]
be its $L$-function, continued to the complex plane. With $L'(s,\eta)$ its derivative in $s$, put
\[
 G_\eta(x)=\sum_{n\le x}\Lambda(n)\eta(n)\left(\frac{x}{n}-1\right)+x\,\frac{L'(1,\eta)}{L(1,\eta)}
 \qquad(x\ge1).
\]
Alp\"oge's inequality bounds a sum over prime powers, weighted by $\log p$ and by weights and cutoffs that Alp\"oge's theta-lift construction chooses, by its main term plus a small error. Counting the weights over the cyclic group, as we do in Section~\ref{sec:weights}, turns Alp\"oge's inequality at any one translate into
\[
 G(x)+G_{\chi_{-q}}(x)-G_{\chi_{-d}}(x)-G_{\chi_{-q}\chi_{-d}}(x)
 \ll_\varepsilon x^{1/2+8\varepsilon},
\]
where $f\ll_\varepsilon g$ means $f\le C_\varepsilon g$ for a constant $C_\varepsilon$ that depends on $\varepsilon$. Using Alp\"oge's estimates for character sums~\citep{alpoge-archive}, we choose $q$ and $d$ in Section~\ref{sec:auxiliary-field} so that each of $G_{\chi_{-q}}$, $G_{\chi_{-d}}$ and $G_{\chi_{-q}\chi_{-d}}$ is at most $x^{1/2+\varepsilon}$ in absolute value throughout the window, and then Alp\"oge's inequality bounds $G$ by a constant times $x^{1/2+8\varepsilon}$ at each point of the mesh.

We state Alp\"oge's inequality at one translate on a mesh as Hypothesis~\ref{hyp:one-shift-arithmetic}, a bound on the excess $D_{u_0}$ of a weighted prime-power sum above its main term, where $u_0$ is the translate. In Section~\ref{sec:weights}, we show that $D_{u_0}$, divided by a positive factor $Q$, equals $G(x)+G_{\chi_{-q}}(x)-G_{\chi_{-d}}(x)-G_{\chi_{-q}\chi_{-d}}(x)$ up to $o(1)$, and the translate may change from one mesh point to the next. Since Hypothesis~\ref{hyp:one-shift-arithmetic} allows arbitrarily small $\varepsilon>0$, we conclude in Theorem~\ref{thm:arithmetic-rh} that every nontrivial zero of $\zeta$ lies on the critical line, and we verify this implication in Lean. The proof of Theorem~\ref{thm:arithmetic-rh} does not use any property of the data in Hypothesis~\ref{hyp:one-shift-arithmetic} beyond the inequalities it states. Conversely, the Riemann hypothesis implies Hypothesis~\ref{hyp:one-shift-arithmetic} (Remark~\ref{rem:converse}), so the two statements are equivalent. In Alp\"oge's construction these data come from chains of theta lifts between Hermitian spaces over a CM field, and Part~II of the author's reconstruction~\citep{adriazola-justrh} reduces Hypothesis~\ref{hyp:one-shift-arithmetic} to statements about these lifts.

\paragraph{Background.}
Riemann~\citep{riemann1859} continued $\zeta$ to the complex plane, proved its functional equation, and related the primes to the zeros of $\zeta$ through an explicit formula. He also stated a count for the zeros up to height $T$ and conjectured that the nontrivial zeros lie on the line $\operatorname{Re}s=1/2$. Von Mangoldt proved the explicit formula for $\psi$ in 1895~\citep{vonmangoldt1895} and the count of zeros in 1905~\citep{vonmangoldt1905}. In 1896 Hadamard~\citep{hadamard1896} and de la Vall\'ee Poussin~\citep{delavalleepoussin1896} proved independently that $\zeta$ does not vanish on the line $\operatorname{Re}s=1$, which gives the prime number theorem, and in 1899 de la Vall\'ee Poussin~\citep{delavalleepoussin1899} widened this to a zero-free region with an explicit error term. The criterion of von Koch in 1901~\citep{vonkoch1901}, its one-sided form from Landau's 1905 theorem on Dirichlet series with nonnegative coefficients~\citep{landau1905}, and the oscillation theorems of Kaczorowski and Pintz~\citep{kaczorowski-pintz} turned statements about zeros into statements about primes, and the criterion of Section~\ref{sec:criterion} belongs to this line.

Our choice of auxiliary primes in Section~\ref{sec:auxiliary-field} draws on later work on quadratic characters. Page's theorem~\citep{page} allows at most one exceptional real zero among the characters of moduli up to a given bound, Siegel's lower bound~\citep{siegel1935} keeps $L(1,\chi)$ away from zero, Gallagher's estimate~\citep{gallagher} counts primes in progressions to large moduli, and Montgomery's zero-density estimate~\citep{montgomerytopics} limits how many characters in a family have zeros near $\operatorname{Re}s=1$. We combine these results with Alp\"oge's estimates for character sums~\citep{alpoge-archive} to choose one pair of primes $q,d$ for a whole window.

\paragraph{Provenance.}
The arithmetic half of the argument comes from the function-field case. Weil~\citep{weil1948} proved the Riemann hypothesis for curves over finite fields in 1948, and Stepanov~\citep{stepanov} found an elementary proof for hyperelliptic curves in 1969 that Bombieri~\citep{bombieri} extended to all curves in 1974. Stepanov's argument builds an auxiliary function that vanishes to high order at every rational point and compares its zeros with its poles. Alp\"oge's plan for the integers replaces the order of vanishing by a chain of theta lifts between Hermitian spaces over a CM field, and Alp\"oge proved the generalized Riemann hypothesis for Dirichlet $L$-functions along this plan as a formal proof in Lean~\citep{alpoge-archive}.

The Lean FRO and the Mathlib Initiative certified the formal proof~\citep{lean-fro-rh}, and Sernau~\citep{sernau-grh} wrote a condensed edition of it. Naskr\k{e}cki~\citep{naskrecki-atlas} and Slijep\v{c}evi\'c~\citep{slijepcevic-outline} unpacked the formal proof into ordinary mathematics, and Zhang~\citep{zhang-note} gave an account of its principal ingredients and their history. Rubinstein~\citep{rubinstein-zeta} wrote an exposition of the argument for $\zeta$, Epstein~\citep{epstein-blueprint} wrote a human-readable blueprint, and Brox~\citep{brox-distill} leads a program to distill the proof into shorter arguments. We write the analytic half of the argument for $\zeta$ as a conventional proof, conditional on Hypothesis~\ref{hyp:one-shift-arithmetic}, and check that proof in Lean~\citep{justrh-lean}.

This paper grew out of the author's own reconstruction~\citep{adriazola-justrh}. Its \href{https://github.com/jimjamzola/RH-Alpoge-Reconstruction/blob/474014578accd25258b4497906dc08beadd38aaa/RH_Route_Notes.tex}{November 21 notes} passed from estimates at every shift to a bound for the prime sum by averaging, and the November 27 manuscript~\citep[\S6]{adriazola-mesh} used one shift at each mesh point and controlled gaps of order $x^{3/4}$ by convexity. For the selection of primes and the arithmetic construction of the weights we use the longer reconstruction~\citep{adriazola-grh}.

\section{An analytic criterion for the Riemann hypothesis}\label{sec:criterion}

This section shows that an upper bound $G(x)\le Cx^\theta$ on long intervals rules out zeros of $\zeta$ with real part greater than $\theta$. If $\zeta$ had a zero with real part greater than $\theta$, then $G$ would exceed $Cx^\theta$ somewhere in every long interval $[Y,Y^\lambda]$, for every constant $C$ (Theorem~\ref{thm:window-criterion}). Lemma~\ref{lem:sparse-sampling} then shows that a bound on $G$ at points spaced at most $Kx^{1-\kappa}$ apart suffices. The arguments go back to Landau~\citep{landau1905} and to Kaczorowski and Pintz~\citep{kaczorowski-pintz}, and we write them out for $G$ so that the paper is self-contained and each step matches our Lean proof.

\subsection{The smoothed prime sum}\label{subsec:smoothed-prime-sum}

Throughout, $G$ denotes the smoothed prime sum of Equation~\eqref{eq:prime-sum}, where $\Lambda$ is the von Mangoldt function and $\gamma$ is Euler's constant. The Mellin transform of $G$ is given by
\begin{equation}\label{eq:mellin-def}
F(s)=\int_1^\infty G(x)x^{-s-1}\,dx
\qquad(\operatorname{Re}s>1).
\end{equation}
The prime-power sum in Equation~\eqref{eq:prime-sum} gives $F$ a double pole at $s=1$, and the terms $-x\log x+(1+\gamma)x$ cancel that pole, so the poles of $F$ in $\operatorname{Re}s>0$ occur precisely at the nontrivial zeros of $\zeta$. The Lean formalization of this manuscript \citep{justrh-lean} defines $G$ as \lean{JustRH.G}.

We first record the growth and regularity of $G$. Mertens' elementary estimate~\cite{mertens1874}, \cite[Theorem~0.20]{vaughan-mertens} gives
\[
\sum_{n\leq x}\frac{\Lambda(n)}{n}
=
\log x+O(1)
\qquad(x\geq 2).
\]
The implied constant is absolute.

The function $G$ is continuous, since the summand of index $n$ vanishes when $x=n$. Away from the integers,
\[
G'(x)
=
\sum_{n\leq x}\frac{\Lambda(n)}{n}-\log x+\gamma,
\]
so Mertens' estimate gives an absolute bound for $|G'|$. Partitioning a finite interval at its integer points and applying the mean value theorem on each piece gives an absolute constant $K$ such that
\[
|G(x)-G(y)|\leq K|x-y|
\qquad(x,y\geq 1).
\]
Since $G(1)=1+\gamma$, there is also an absolute constant $B>0$ with
\begin{equation}\label{eq:linear-growth}
|G(x)|\leq Bx
\qquad(x\geq 1).
\end{equation}

For $\operatorname{Re}s>1$, the Euler product gives the absolutely convergent identity~\cite[Eq.~(27.4.12)]{dlmf-number-theory}
\[
-\frac{\zeta'(s)}{\zeta(s)}
=
\sum_{n\geq 1}\frac{\Lambda(n)}{n^s}.
\]
For every integer $n\geq 1$,
\[
\int_n^\infty
\left(\frac{x}{n}-1\right)x^{-s-1}\,dx
=
\frac{n^{-s}}{s(s-1)}.
\]
Absolute convergence justifies the interchange of summation and integration. Indeed, if $\sigma=\operatorname{Re}s>1$, the sum of the integrals of the absolute values is at most
\[
\frac{1}{\sigma(\sigma-1)}
\sum_{n\geq 1}\frac{\Lambda(n)}{n^\sigma}<\infty.
\]
Also,
\[
\int_1^\infty x\log x\,x^{-s-1}\,dx
=
\frac{1}{(s-1)^2},
\qquad
\int_1^\infty x\,x^{-s-1}\,dx
=
\frac{1}{s-1}.
\]
Consequently
\begin{equation}\label{eq:mellin-transform}
\begin{aligned}
F(s)
&=
-\frac{\zeta'(s)}{\zeta(s)}\frac{1}{s(s-1)}
-\frac{1}{(s-1)^2}
+\frac{1+\gamma}{s-1}
\qquad(\operatorname{Re}s>1).
\end{aligned}
\end{equation}

The meromorphic continuation~\cite{riemann1859} and Laurent expansion of $\zeta$~\cite[Eq.~(25.2.4)]{dlmf-zeta} give
\[
-\frac{\zeta'(s)}{\zeta(s)}
=
\frac{1}{s-1}-\gamma+O(s-1).
\]
Since
\[
\frac{1}{s(s-1)}
=
\frac{1}{s-1}-1+O(s-1),
\]
the first term on the right of Equation~\eqref{eq:mellin-transform} has principal part
\[
\frac{1}{(s-1)^2}-\frac{1+\gamma}{s-1}.
\]
The two correction terms cancel this principal part. Thus $F$ extends meromorphically to $\mathbb C$ and is holomorphic at $s=1$.

Let $\rho$ be a zero of $\zeta$ with $\operatorname{Re}\rho>0$, of multiplicity $m_\rho$. Writing
\[
\zeta(s)=(s-\rho)^{m_\rho}h(s),
\qquad h(\rho)\ne 0,
\]
shows that $F$ has a simple pole at $\rho$, with residue
\begin{equation}\label{eq:pole-residue}
R_\rho
:=
\operatorname*{Res}_{s=\rho}F(s)
=
-\frac{m_\rho}{\rho(\rho-1)}.
\end{equation}
In particular, the residue is nonzero even when the zero is multiple. These are all the poles of $F$ in $\operatorname{Re}s>0$.

The function $F$ does not have positive real poles. For real $0<t<1$, the alternating representation of $\zeta$~\cite[Eq.~(25.2.3)]{dlmf-zeta} gives
\[
(1-2^{1-t})\zeta(t)
=
\sum_{j\geq 1}
\left((2j-1)^{-t}-(2j)^{-t}\right)>0.
\]
Since $1-2^{1-t}<0$, the alternating series gives $\zeta(t)<0$. The point $s=1$ is removable for $F$, and $F$ is holomorphic in $\operatorname{Re}s>1$ by Equation~\eqref{eq:mellin-def}. Finally, because $G$ is real,
\[
F(\overline{s})=\overline{F(s)}.
\]
The poles of $F$ therefore occur in conjugate pairs, with conjugate residues.

The poles of $F$ also give an exact formula for $G$. The proofs below do not use it, but it shows what the criteria of this section measure. Since
\[
\sum_{n\le x}\Lambda(n)\left(\frac xn-1\right)=x\int_1^x\frac{\psi(t)}{t^{2}}\,dt,
\qquad
\psi(t)=\sum_{n\le t}\Lambda(n),
\]
integrating von Mangoldt's explicit formula for $\psi$~\cite{vonmangoldt1895}, \cite[Ch.~17]{davenport} term by term gives, for $x>1$,
\begin{equation}\label{eq:explicit-G}
G(x)
=
\log 2\pi
+\sum_{\rho}\frac{x^{\rho}}{\rho(1-\rho)}
-\sum_{k\geq1}\frac{x^{-2k}}{2k(2k+1)},
\end{equation}
where $\rho$ runs over the nontrivial zeros of $\zeta$ counted with multiplicity. Each nontrivial zero contributes $x^\rho$ times its residue in Equation~\eqref{eq:pole-residue}, the constant $\log 2\pi$ is the residue of $F$ at $s=0$, and the last sum comes from the trivial zeros. The number of zeros with imaginary part between $0$ and $T$ grows like $T\log T$~\cite{vonmangoldt1905}, \cite[Ch.~15]{davenport}, so the sum over $\rho$ converges absolutely. Davenport's evaluation of the sum of $1/\rho$ over the nontrivial zeros~\cite[Ch.~12]{davenport} gives
\begin{equation}\label{eq:c0}
c_0
=
\sum_{\rho}\frac{1}{\rho(1-\rho)}
=
2+\gamma-\log 4\pi
\approx 0.0462 .
\end{equation}

A simple zero $\rho=1/2+i\tau$ with $\tau>0$ has $\rho(1-\rho)=1/4+\tau^{2}$, and the two terms of Equation~\eqref{eq:explicit-G} that belong to $\rho$ and its conjugate combine to
\begin{equation}\label{eq:explicit-pair}
\frac{x^{\rho}}{\rho(1-\rho)}+\frac{x^{\overline\rho}}{\overline\rho(1-\overline\rho)}
=
\frac{2\sqrt x\,\cos(\tau\log x)}{1/4+\tau^{2}}
\end{equation}
Under the Riemann hypothesis every nontrivial zero gives a term of this form, with its multiplicity as a factor, and Equation~\eqref{eq:explicit-G} gives
\begin{equation}\label{eq:G-RH-bound}
G(x)\le\log2\pi+c_0\sqrt x
\qquad(x>1).
\end{equation}
Thus the Riemann hypothesis implies the window bound in Equation~\eqref{eq:window-bound} with $\theta=1/2$, and Theorem~\ref{thm:window-criterion} below proves the converse of this implication.

\begin{figure}[t]
\centering
\includegraphics{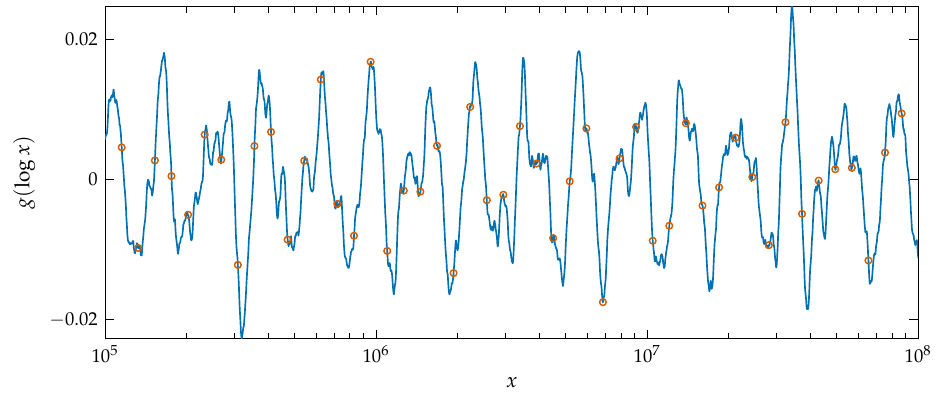}
\caption{The function $g$ of Equation~\eqref{eq:G-log-scale} for $10^{5}\le x\le10^{8}$, computed from the primes (solid blue) and from the explicit formula, Equation~\eqref{eq:explicit-G}, with the first $3000$ zeros of $\zeta$ (circles).}
\label{fig:explicit-formula}
\end{figure}

\begin{figure}[t]
\centering
\includegraphics{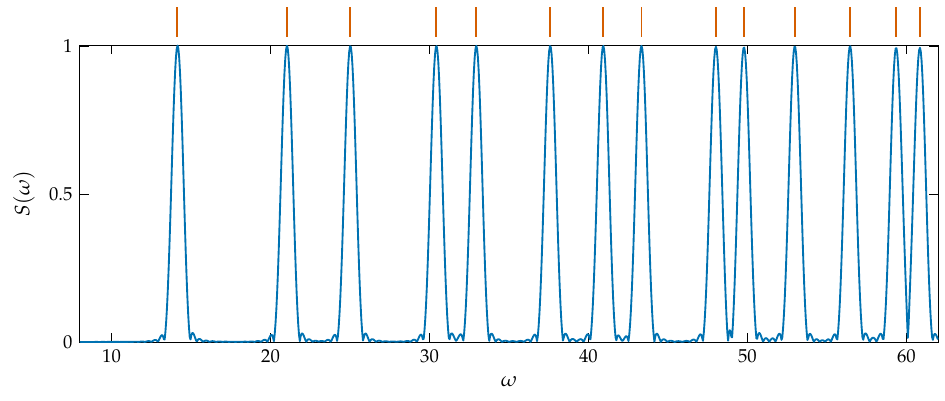}
\caption{The normalized spectrum $S$ of $g$ in Equation~\eqref{eq:normalized-spectrum}, computed from the primes up to $10^{8}$. The ticks at the top mark the imaginary parts of the first fourteen zeros of $\zeta$.}
\label{fig:spectrum}
\end{figure}

To compare Equation~\eqref{eq:explicit-G} with the primes, put
\begin{equation}\label{eq:G-log-scale}
g(u)=\bigl(G(e^{u})-\log 2\pi\bigr)e^{-u/2}.
\end{equation}
By Equation~\eqref{eq:explicit-pair}, a simple zero $1/2+i\tau$ adds the cosine $2\cos(\tau u)/(1/4+\tau^{2})$ to $g$. Figure~\ref{fig:explicit-formula} shows $g$ computed from the primes up to $10^{8}$ beside the same function computed from Equation~\eqref{eq:explicit-G} with the first $3000$ zeros, and the two agree to within $10^{-5}$. To read the zeros off the primes, we compute the amplitude spectrum $\lvert\widehat g(\omega)\rvert$ of $g$ on $\log 20\le u\le\log 10^{8}$ with a fast Fourier transform and a Hann window, normalized so that a cosine $A\cos(\tau u)$ gives a peak of height $A$ at $\omega=\tau$. Each simple zero on the critical line then gives a peak of height one at $\omega=\tau$ in
\begin{equation}\label{eq:normalized-spectrum}
S(\omega)=\frac12\left(\frac14+\omega^{2}\right)\lvert\widehat g(\omega)\rvert .
\end{equation}
Figure~\ref{fig:spectrum} shows these peaks at the first fourteen zeros, each with height within $0.008$ of one.

\subsection{Integral tails, cosine phases and nearest poles}\label{subsec:lemmas}

The first lemma bounds the portions of an exponential integral outside a prescribed interval. Put
\[
I(t)=t-1-\log t
\qquad(t>0).
\]
Then $I(t)\geq 0$, with equality exactly at $t=1$. Moreover,
\[
I'(t)=1-\frac1t,
\]
so $I$ decreases on $(0,1)$ and increases on $(1,\infty)$.

\begin{lemma}\label{thm:exponential-tails}
Let $n\geq 1$ be an integer, let $a,U>0$, and put $z=aU/n$. If $z\leq 1$, then
\[
\int_0^U e^{-au}\frac{u^{n-1}}{(n-1)!}\,du
\leq
a^{-n}e^{-nI(z)}.
\]
If $z\geq 1$, then
\[
\int_U^\infty e^{-au}\frac{u^{n-1}}{(n-1)!}\,du
\leq
a^{-n}e^{-nI(z)}.
\]
\end{lemma}

\begin{proof}
Put $b=n/U$. When $z\leq 1$, we have $b\geq a$, and for $0\leq u\leq U$,
\[
e^{-au}
=
e^{-bu}e^{(b-a)u}
\leq
e^{(b-a)U}e^{-bu}.
\]
Hence
\[
\int_0^U e^{-au}\frac{u^{n-1}}{(n-1)!}\,du
\leq
e^{(b-a)U}
\int_0^\infty e^{-bu}\frac{u^{n-1}}{(n-1)!}\,du
=
e^{(b-a)U}b^{-n}.
\]
Since $aU=nz$ and $b=a/z$, the last expression equals
\[
a^{-n}\exp\!\bigl(n(1-z+\log z)\bigr)
=
a^{-n}e^{-nI(z)}.
\]

When $z\geq 1$, we have $b\leq a$, and the same comparison holds for $u\geq U$,
\[
e^{-au}
=
e^{-bu}e^{(b-a)u}
\leq
e^{(b-a)U}e^{-bu}.
\]
Integration over $[U,\infty)$ gives the second inequality.
\end{proof}

\begin{figure}[t]
\centering
\includegraphics{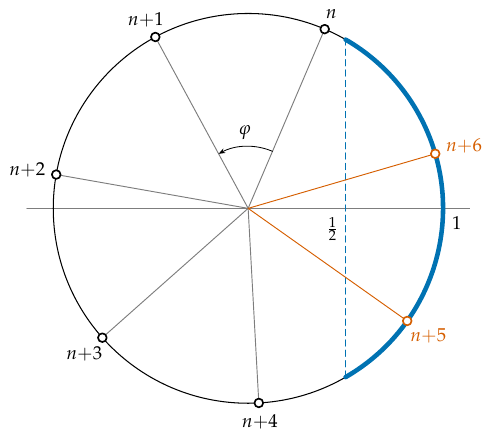}
\caption{The angles $\alpha+j\varphi$ of Lemma~\ref{thm:cosine-blocks} on the unit circle, for $\varphi=0.9$ and the $N_\varphi=7$ consecutive integers $j$ from $n$ to $n+6$. The thick arc is where the cosine is at least $1/2$, and the angles on it are drawn in orange.}
\label{fig:cosine-blocks}
\end{figure}

The contribution of a conjugate pair of poles contains a cosine factor. We need a positive lower bound for that factor at least once in each block of indices of a fixed length. Figure~\ref{fig:cosine-blocks} shows the worst case, a block that starts just past the arc on which the cosine is at least $1/2$.

\begin{lemma}\label{thm:cosine-blocks}
Let $0<\varphi<\pi/2$, and let $\alpha\in\mathbb R$. Every block of
\[
N_\varphi=\left\lceil\frac{2\pi}{\varphi}\right\rceil
\]
consecutive integers contains an integer $j$ such that
\[
\cos(\alpha+j\varphi)\geq \frac12.
\]
\end{lemma}

\begin{proof}
The intervals on which the cosine is less than $1/2$ have length $4\pi/3$. Intervals of length $2\pi/3$, on which the cosine is at least $1/2$, separate them. Since the successive angles advance by
\[
\varphi<\frac{\pi}{2}<\frac{2\pi}{3},
\]
no step can cross an entire interval on which the cosine is at least $1/2$.

If all $N_\varphi$ angles had cosine less than $1/2$, they would therefore lie in one interval of length $4\pi/3$. But their span is
\[
(N_\varphi-1)\varphi
\geq 2\pi-\varphi
>
\frac{4\pi}{3}.
\]
The span exceeds the length of a single interval on which the cosine is less than $1/2$.
\end{proof}

The proof of Theorem~\ref{thm:window-criterion} expands the Mellin transform $F$ in a Taylor series about a large real point $\sigma$. Starting from any pole of $F$ to the right of the line $\operatorname{Re}s=\theta$, Lemma~\ref{thm:nearest-poles} chooses $\sigma$ so that the poles of $F$ nearest to $\sigma$ form exactly one conjugate pair. The residues of $F$ at that pair give the leading term of the Taylor coefficients of $F$ at $\sigma$.

\begin{lemma}\label{thm:nearest-poles}
Let
\[
P\subset\{s\in\mathbb C:\operatorname{Re}s\leq 1\}
\]
be a closed discrete set stable under complex conjugation, and suppose that $P$ does not contain a positive real point. Let $0\leq\theta<1$, and suppose that
\[
\rho_0=\beta_0+i\gamma_0\in P,
\qquad \beta_0>\theta.
\]
Put
\[
\theta'=\frac{\theta+\beta_0}{2}.
\]
For arbitrarily large real $\sigma>1$, the points of $P$ nearest to $\sigma$ form one conjugate pair $\rho,\overline{\rho}$, with $\operatorname{Im}\rho>0$. Their common distance $r$ satisfies
\begin{equation}\label{eq:nearest-distance}
\sigma-1<r<\sigma-\theta'.
\end{equation}
In particular, $r/(\sigma-1)$ tends to $1$ as $\sigma$ tends to infinity through these choices.
\end{lemma}

\begin{proof}
For all sufficiently large real $\sigma$,
\[
\begin{aligned}
(\sigma-\theta')^2-|\sigma-\rho_0|^2
&=
2\sigma(\beta_0-\theta')
+\theta'^2-|\rho_0|^2\\
&>0.
\end{aligned}
\]
Some point of $P$ attains the distance from $\sigma$ to $P$, because a bounded closed disc contains finitely many points of $P$. Thus
\[
r\leq|\sigma-\rho_0|<\sigma-\theta'.
\]
Every nearest point $p$ consequently has $\operatorname{Re}p>\theta'$, since otherwise
\[
|\sigma-p|
\geq \sigma-\operatorname{Re}p
\geq \sigma-\theta'.
\]
Such a point is nonreal, since $\theta'>0$.

For distinct $p,q\in P$, equality of their distances from a real $\sigma$ is equivalent to
\[
2\sigma(\operatorname{Re}q-\operatorname{Re}p)
=
|q|^2-|p|^2.
\]
If their real parts differ, this equation holds for at most one value of $\sigma$. If their real parts agree, equality of their absolute values forces $q=\overline p$. Since $P$ is countable, we may exclude a countable set of real centers and arrange that the nearest points form one conjugate pair.

Every point of $P$ has real part at most $1$, and $1\notin P$. Hence its distance from $\sigma>1$ is strictly greater than $\sigma-1$. We have proved
\[
1<
\frac{r}{\sigma-1}
<
\frac{\sigma-\theta'}{\sigma-1},
\]
whose right side tends to $1$.
\end{proof}

\begin{figure}[t]
\centering
\includegraphics{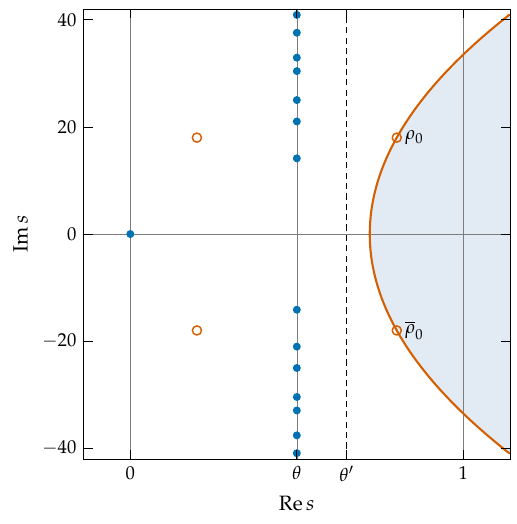}
\caption{Lemma~\ref{thm:nearest-poles} with $\theta=1/2$ and $\sigma=2000$, with the horizontal axis magnified. Filled points are poles of $F$, namely $s=0$ and the zeros of $\zeta$ with $\lvert\operatorname{Im}s\rvert\le42$. Open points are the hypothetical zero $\rho_0=0.8+18i$, its conjugate, and their reflections in the line $\operatorname{Re}s=1/2$. The curve is the circle about $\sigma$ through $\rho_0$ and $\overline\rho_0$ and bounds the shaded disc. The dashed line is $\operatorname{Re}s=\theta'$, and the circle stays to the right of it, as Equation~\eqref{eq:nearest-distance} requires.}
\label{fig:nearest-poles}
\end{figure}

Lemma~\ref{thm:nearest-poles} starts from a pole to the right of the line $\operatorname{Re}s=\theta$, and the zeros of $\zeta$ that we can compute do not give one. Figure~\ref{fig:nearest-poles} therefore adds a hypothetical zero $\rho_0=0.8+18i$, with the poles that conjugation and the functional equation pair with it, and takes $\theta=1/2$. From $\sigma=2000$ the circle through $\rho_0$ and $\overline\rho_0$ crosses the real axis between $\theta'=0.65$ and $1$, as Equation~\eqref{eq:nearest-distance} requires.

\subsection{The window criterion}\label{subsec:window-criterion}

A zero of $\zeta$ with real part $\beta_0>\theta$ gives $F$ a pole, and for a large real point $\sigma$ the pair of poles nearest to $\sigma$ makes some Taylor coefficients of $F$ at $\sigma$ positive and large. Differentiating Equation~\eqref{eq:mellin-def} under the integral sign writes the same coefficients as integrals of $G(e^u)e^{-u}$ against the kernel $e^{-(\sigma-1)u}u^{n-1}/(n-1)!$, and Lemma~\ref{thm:exponential-tails} makes the parts of these integrals with $u$ outside $[\log Y,\lambda\log Y]$ exponentially small when $n/(\sigma-1)$ lies strictly inside that interval. An upper bound for $G$ on $[Y,Y^\lambda]$ then bounds the remaining part, and the two estimates for the same coefficients contradict each other.

\begin{theorem}[\lean{JustRH.window_criterion}]\label{thm:window-criterion}
Let $0\leq\theta<1$. Suppose that there are constants $\lambda>1$ and $C>0$ such that, for arbitrarily large real $Y$,
\begin{equation}\label{eq:window-bound}
G(x)\leq Cx^\theta
\qquad(Y\leq x\leq Y^\lambda).
\end{equation}
Then $\zeta$ does not have zeros in the half-plane $\operatorname{Re}s>\theta$.
\end{theorem}

\begin{proof}
Suppose that $\zeta$ has a zero $\rho_0$ with
\[
\beta_0:=\operatorname{Re}\rho_0>\theta.
\]
Equation~\eqref{eq:pole-residue} gives a pole of $F$ at $\rho_0$. Let $P$ be the set of all poles of $F$, and put
\[
\theta'=\frac{\theta+\beta_0}{2}.
\]

Choose real numbers
\[
1<c_1<c_2<\lambda,
\]
and put
\[
d=
\min\left\{
I(1/c_1),\,
I(\lambda/c_2)
\right\}>0.
\]
The positivity follows from $1/c_1<1<\lambda/c_2$.

The pole set $P$ satisfies the hypotheses of Lemma~\ref{thm:nearest-poles}. We may therefore choose a real $\sigma>1$, with nearest poles $\rho,\overline{\rho}$, such that, on writing
\[
a=\sigma-1,
\qquad
r=|\sigma-\rho|,
\]
we have
\[
a<r<\sigma-\theta',
\qquad
\log\frac ra<\frac d2.
\]
Fix this choice, and put
\[
q=\frac{r}{\sigma-\theta}.
\]
Then $0<q<1$. All these quantities remain fixed as $Y$ varies.

For an integer $n\geq 1$, define
\begin{equation}\label{eq:coefficient-integral}
T_{n-1}
=
\frac{(-1)^{n-1}}{(n-1)!}F^{(n-1)}(\sigma)
=
\int_0^\infty
G(e^u)e^{-\sigma u}
\frac{u^{n-1}}{(n-1)!}\,du.
\end{equation}
The bound in Equation~\eqref{eq:linear-growth} justifies differentiation under the integral.

Let $R_\rho\ne 0$ be the residue of $F$ at $\rho$. Subtracting the two principal parts gives
\[
Q(s)
=
F(s)
-\frac{R_\rho}{s-\rho}
-\frac{\overline{R_\rho}}{s-\overline{\rho}}.
\]
Because the nearest poles are exactly $\rho$ and $\overline{\rho}$ and $P$ is discrete, there is a radius $R_*>r$ such that $Q$ is holomorphic on a neighborhood of the closed disc
\[
|s-\sigma|\leq R_*.
\]
Cauchy's estimate gives
\[
\frac{|Q^{(n-1)}(\sigma)|}{(n-1)!}
\leq M R_*^{1-n},
\qquad
M=\max_{|s-\sigma|=R_*}|Q(s)|.
\]

Write
\[
\sigma-\rho=re^{-i\varphi},
\qquad
R_\rho=|R_\rho|e^{i\alpha},
\]
where $0<\varphi<\pi/2$. Differentiating the principal parts in Equation~\eqref{eq:coefficient-integral}, we obtain
\begin{equation}\label{eq:coefficient-poles}
T_{n-1}
=
2|R_\rho|r^{-n}\cos(\alpha+n\varphi)+E_n,
\qquad
|E_n|\leq M R_*^{1-n}.
\end{equation}
Since $r<R_*$,
\[
r^n|E_n|
\leq
M R_*\left(\frac{r}{R_*}\right)^n,
\qquad
\lim_{n\to\infty}r^n|E_n|=0.
\]

Call an integer $n$ good if
\[
\cos(\alpha+n\varphi)\geq \frac12.
\]
Lemma~\ref{thm:cosine-blocks} gives a fixed integer $N_\varphi$ such that every block of $N_\varphi$ consecutive integers contains a good integer. By Equation~\eqref{eq:coefficient-poles}, there is an $n_0$ such that every good $n\geq n_0$ satisfies
\begin{equation}\label{eq:coefficient-lower-bound}
T_{n-1}
\geq
\frac{|R_\rho|}{2}\,r^{-n}.
\end{equation}

Let $Y>1$ be one of the values for which Equation~\eqref{eq:window-bound} holds, and put $L=\log Y$. Consider integers $n$ in the interval
\begin{equation}\label{eq:index-window}
c_1aL\leq n\leq c_2aL.
\end{equation}
For these integers,
\[
\frac{aL}{n}\leq\frac1{c_1}<1,
\qquad
\frac{a\lambda L}{n}\geq\frac{\lambda}{c_2}>1.
\]
The monotonicity of $I$ gives
\[
I(aL/n)\geq I(1/c_1)\geq d,
\qquad
I(a\lambda L/n)\geq I(\lambda/c_2)\geq d.
\]
Applying Lemma~\ref{thm:exponential-tails} at the two ends of the window,
\begin{equation}\label{eq:tail-estimate}
\begin{aligned}
&\int_0^L e^{-au}\frac{u^{n-1}}{(n-1)!}\,du
+
\int_{\lambda L}^\infty
e^{-au}\frac{u^{n-1}}{(n-1)!}\,du\\
&\hspace{4em}\leq
2a^{-n}e^{-dn}
=
2r^{-n}\exp\!\left(n\log\frac ra-dn\right)
\leq
2r^{-n}e^{-dn/2}.
\end{aligned}
\end{equation}
On these outer intervals, Equation~\eqref{eq:linear-growth} gives
\[
|G(e^u)|e^{-\sigma u}\leq Be^{-au}.
\]

On the middle interval, Equation~\eqref{eq:window-bound} gives
\[
G(e^u)e^{-\sigma u}
\leq
Ce^{-(\sigma-\theta)u}.
\]
Since $C>0$,
\[
\begin{aligned}
\int_L^{\lambda L}
G(e^u)e^{-\sigma u}
\frac{u^{n-1}}{(n-1)!}\,du
&\leq
C\int_0^\infty
e^{-(\sigma-\theta)u}
\frac{u^{n-1}}{(n-1)!}\,du\\
&=
C(\sigma-\theta)^{-n}
=
Cq^n r^{-n}.
\end{aligned}
\]
Together with Equation~\eqref{eq:tail-estimate}, this proves the upper bound
\begin{equation}\label{eq:coefficient-upper-bound}
T_{n-1}
\leq
r^{-n}\left(2Be^{-dn/2}+Cq^n\right)
\qquad(c_1aL\leq n\leq c_2aL).
\end{equation}

The length of the interval in Equation~\eqref{eq:index-window} satisfies
\[
(c_2-c_1)a\log Y \xrightarrow{Y\to\infty} \infty.
\]
For every sufficiently large $Y$ satisfying Equation~\eqref{eq:window-bound}, the interval of indices therefore contains $N_\varphi$ consecutive integers, all at least $n_0$. Choose a good integer $n$ among them. Comparing Equations~\eqref{eq:coefficient-lower-bound} and~\eqref{eq:coefficient-upper-bound} gives
\[
\frac{|R_\rho|}{2}
\leq
2Be^{-dn/2}+Cq^n.
\]
The bound $n\geq c_1a\log Y$ makes $n$ arbitrarily large. Since $d>0$ and $0<q<1$, the right side tends to zero as $n\to\infty$, contradicting $R_\rho\ne 0$.
\end{proof}

In contrapositive form, Theorem~\ref{thm:window-criterion} says that a zero with real part greater than $\theta$ forces the following behavior. For every fixed $\lambda>1$ and $C>0$, every sufficiently large window $[Y,Y^\lambda]$ contains a point $x$ with
\[
G(x)>Cx^\theta.
\]

\begin{figure}[!htb]
\centering
\includegraphics{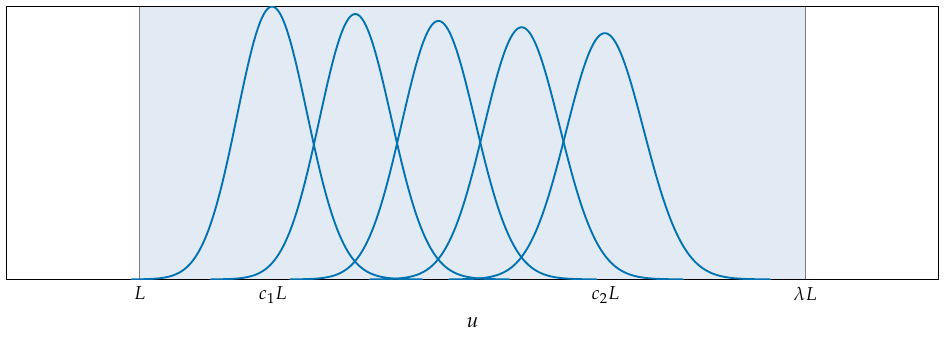}
\caption{The integrands of Equation~\eqref{eq:tail-estimate}, normalized to total integral one, for five integers $n$ in the range in Equation~\eqref{eq:index-window}, with $aL=1600$, $\lambda=3/2$, $c_1=1.1$ and $c_2=1.35$. The shaded band marks the window $L\le u\le\lambda L$ of the proof of Theorem~\ref{thm:window-criterion}.}
\label{fig:kernels}
\end{figure}

Figure~\ref{fig:kernels} shows why one window suffices in the proof. Each integrand of Equation~\eqref{eq:tail-estimate} peaks near $n/a$, between $c_1L$ and $c_2L$, and the window $L\le u\le\lambda L$ holds all of its integral except the two tails. After normalization to total integral one, Lemma~\ref{thm:exponential-tails} bounds the two tails together by $2e^{-dn}$.

\subsection{The estimate sufficient for the Riemann hypothesis}\label{subsec:rh-estimate}

The bound for $G$ that \S\ref{sec:arithmetic-bound} derives from Hypothesis~\ref{hyp:one-shift-arithmetic} has exponent $1/2+8\varepsilon$. Since Hypothesis~\ref{hyp:one-shift-arithmetic} allows arbitrarily small $\varepsilon$, any fixed coefficient $c$ in an exponent $1/2+c\varepsilon$ suffices. Corollary~\ref{thm:rh-criterion} states the criterion in this form.

\begin{corollary}[\lean{JustRH.rh_criterion}]\label{thm:rh-criterion}
Fix $c>0$. Suppose that, for every sufficiently small $\varepsilon>0$, there are constants
\[
\lambda_\varepsilon>1,
\qquad
C_\varepsilon>0
\]
such that, for arbitrarily large real $Y$,
\begin{equation}\label{eq:rh-window-bound}
G(x)
\leq
C_\varepsilon x^{1/2+c\varepsilon}
\qquad
(Y\leq x\leq Y^{\lambda_\varepsilon}).
\end{equation}
Then the Riemann hypothesis holds.
\end{corollary}

\begin{proof}
Suppose that $\zeta$ has a zero $\rho$ with
\[
\operatorname{Re}\rho>\frac12.
\]
Choose $\varepsilon>0$ small enough that Equation~\eqref{eq:rh-window-bound} holds and
\[
\frac12+c\varepsilon
<
\min\{\operatorname{Re}\rho,1\}.
\]
Theorem~\ref{thm:window-criterion}, with
\[
\theta=\frac12+c\varepsilon,
\qquad
\lambda=\lambda_\varepsilon,
\qquad
C=C_\varepsilon,
\]
excludes this zero. Thus $\zeta$ does not have zeros with real part greater than $1/2$.

The functional equation~\cite{riemann1859}, \cite[Eqs.~(25.4.3)--(25.4.4)]{dlmf-zeta}
\[
\xi(s)=\xi(1-s),
\qquad
\xi(s)=\frac12s(s-1)\pi^{-s/2}\Gamma(s/2)\zeta(s),
\]
reflects every nontrivial zero to a nontrivial zero on the other side of the line $\operatorname{Re}s=1/2$. Hence every nontrivial zero has real part at least $1/2$, and all nontrivial zeros lie on that line.
\end{proof}

For each fixed $\varepsilon$, the constants in Equation~\eqref{eq:rh-window-bound} must work throughout an unbounded family of windows. The constants, the starting threshold, and the windows themselves may depend on $\varepsilon$. We fix the coefficient $c$ before choosing $\varepsilon$. It therefore suffices to construct, for every sufficiently small $\varepsilon>0$, arbitrarily large windows $[Y,Y^{3/2}]$ on which
\[
G(x)\ll_\varepsilon x^{1/2+c\varepsilon}
\]
with one fixed $c$. Sections~\ref{sec:weights} and~\ref{sec:arithmetic-bound} derive the mesh estimate from a bound for the excess at one shift.

\begin{remark}[Comparison with Alp\"oge's formal proof]\label{rem:source-trace}
A separate \href{https://github.com/jimjamzola/RH-Alpoge-Reconstruction/tree/0333315e5efabdc646621d3cf7a276682e99214e/audit/source_trace_window}{Lean calculation} specializes a window estimate of Alp\"oge~\citep{alpoge-archive} to the character of conductor one. With the hypotheses of Alp\"oge's window estimate, the calculation gives $G(x)\le x^{1/2+\delta}$ throughout arbitrarily large windows $[Y,Y^{3/2}]$, for each $\delta>0$. Corollary~\ref{thm:rh-criterion} applies with $c=1$. Theorem~\ref{thm:arithmetic-rh} derives its estimate from Hypothesis~\ref{hyp:one-shift-arithmetic}.
\end{remark}

\subsection{Sampling on sparse meshes}\label{subsec:sparse-sampling}

Theorem~\ref{thm:window-criterion} asks for the window bound at every point of a window. A gap of length $O(x^{1-\kappa})$ after $x$ makes the change in $G$ across the gap smaller by a factor $x^{\kappa}$ than across a gap of length $x$. Lemma~\ref{lem:sparse-sampling} uses this to pass from a bound at the points of a mesh to the window bound. GitHub user \texttt{erythrofr} proposed this argument in \href{https://github.com/jimjamzola/RH-Alpoge-Reconstruction/issues/30}{issue~30 of the author's public repository} for the reconstruction~\citep{adriazola-justrh}, and it resembles the way Polak~\citep{polak-tent} uses the supremum of the real parts of the zeros to bound the variation of a prime statistic between samples.

\begin{lemma}[sparse sampling, \lean{JustRH.sparse_sampling}]\label{lem:sparse-sampling}
Fix $0\le\theta<1$, $\lambda>1$, $0<\kappa<1$ and $C,K>0$.
Suppose that for arbitrarily large real $Y$ there is a finite mesh
\[
 Y=x_0<\cdots<x_\nu=Y^\lambda
\]
such that $x_{i+1}-x_i\le Kx_i^{1-\kappa}$ for $0\le i<\nu$
and $G(x_i)\le Cx_i^\theta$ at every node.
Then every nontrivial zero of $\zeta$ has real part at most $\theta$.
\end{lemma}

\begin{proof}
Put $\Theta=\sup_\rho\operatorname{Re}\rho$, where $\rho$ runs over
the nontrivial zeros, and put $\psi(t)=\sum_{n\le t}\Lambda(n)$.
Unconditionally $1/2\le\Theta\le1$, and
\begin{equation}\label{eq:sampling-psi}
 |\psi(t)-t|\le A t^\Theta\log^2(2t)\qquad(t\ge2)
\end{equation}
for an absolute constant $A>0$.
For $t\ge2$, put $x=\lfloor t\rfloor+1/2$. Then $\psi(t)=\psi(x)$ and $|x-t|\le1/2$. Apply von Mangoldt's explicit formula~\citep{vonmangoldt1895} at the half-integer $x$ with a truncation height $T$ comparable to $x$ \citep[Theorem~1]{kedlaya-von-mangoldt}. The truncation error is $O(\log^2(2x))$. Counting zeros with multiplicities, the unit-interval zero estimate \citep[Lemma~4]{kedlaya-von-mangoldt} gives $\sum_{|\operatorname{Im}\rho|\le T}1/|\rho|\ll\log^2(2T)$. Since $|x^\rho|\le x^\Theta$ and $x\asymp t$, the formula implies Equation~\eqref{eq:sampling-psi}, including the case $\Theta=1$.

Away from the integers, Equation~\eqref{eq:prime-sum} gives
$tG'(t)-G(t)=\psi(t)-t$. Integrate the derivative of $G(t)/t$ between successive integers. Continuity at the endpoints lets us add the integrals to obtain, for $2\le u\le y$,
\begin{equation}\label{eq:sampling-identity}
 G(y)=\frac yuG(u)+y\int_u^y\frac{\psi(t)-t}{t^2}\,dt.
\end{equation}
For $y$ in the window let $u$ be the largest mesh point at most $y$. Then
$0\le y-u\le Ku^{1-\kappa}$ and $y/u\le1+Ku^{-\kappa}\le2$
for all sufficiently large windows. The multiplier $y/u$ is positive,
so the one-sided bound at $u$ suffices. By
Equations~\eqref{eq:sampling-psi}--\eqref{eq:sampling-identity}, there are
constants $C_1,C_2>0$, independent of the window, such that
\begin{equation}\label{eq:sampling-propagation}
 G(y)\le C_1 y^\theta+C_2 y^{\Theta-\kappa}\log^2(2y)
 \qquad(Y\le y\le Y^\lambda).
\end{equation}
Since $t^{\Theta-2}\le u^{\Theta-2}$ for $t\ge u$, the gap bound controls the integral term in Equation~\eqref{eq:sampling-identity} by
$AKy u^{\Theta-1-\kappa}\log^2(2y)
\le4AKy^{\Theta-\kappa}\log^2(2y)$.

If $\Theta>\theta$, choose
\[
 \max\{\theta,\Theta-\kappa\}<\theta'<\Theta.
\]
Then Equation~\eqref{eq:sampling-propagation} gives
$G(y)\le C' y^{\theta'}$ on arbitrarily large full windows, with one
constant $C'>0$. Since $0\le\theta'<1$,
Theorem~\ref{thm:window-criterion} excludes all zeros with real part
greater than $\theta'$, contradicting the definition of $\Theta$.
Thus $\Theta\le\theta$.
\end{proof}

\begin{corollary}[samples at perfect powers]\label{cor:power-sampling}
Fix an integer $k\ge2$, $0\le\theta<1$, $\lambda>1$ and $C>0$.
Suppose that for arbitrarily large real $Y$,
\[
 G(n^k)\le C(n^k)^\theta
 \qquad\text{whenever }n\in\mathbb Z_{\ge1},\quad Y\le n^k\le Y^\lambda.
\]
Then every nontrivial zero of $\zeta$ has real part at most $\theta$.
\end{corollary}

\begin{proof}
Let $\Theta$ be the supremum of the real parts of the nontrivial
zeros, as in the proof of Lemma~\ref{lem:sparse-sampling}.
Choose $1<\lambda'<\lambda$ and put $Z=2Y$.
For large $Y$, $[Z,Z^{\lambda'}]\subset[Y,Y^\lambda]$.
Consecutive $k$th powers have gaps at most $K_k u^{1-1/k}$ after a
node $u$, for a constant $K_k$ depending only on $k$.
For each $y\in[Z,Z^{\lambda'}]$ the preceding $k$th power
$u=\lfloor y^{1/k}\rfloor^k$ belongs to $[Y,Y^\lambda]$ once $Y$
is large. The comparison in Equation~\eqref{eq:sampling-propagation} therefore
holds throughout $[Z,Z^{\lambda'}]$ with $\kappa=1/k$.
If $\Theta>\theta$, choose
$\max\{\theta,\Theta-1/k\}<\theta'<\Theta$.
The resulting bound $G(y)\le C'y^{\theta'}$ on these arbitrarily large
windows contradicts Theorem~\ref{thm:window-criterion}, as in the proof of Lemma~\ref{lem:sparse-sampling}.
Passing to $[Z,Z^{\lambda'}]$ allows both endpoints of the original window to fall between perfect powers.
\end{proof}

\begin{figure}[t]
\centering
\includegraphics{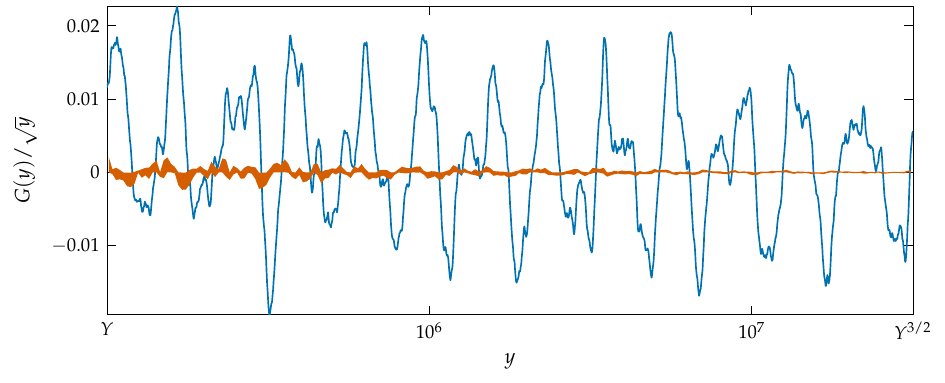}
\caption{The function $G(y)/\sqrt y$ (curve) and the integral term of Equation~\eqref{eq:sampling-identity} divided by $\sqrt y$ (band), with $u$ the largest perfect square at most $y$, on the window $Y\le y\le Y^{3/2}$ for $Y=10^{5}$.}
\label{fig:sampling}
\end{figure}

Figure~\ref{fig:sampling} shows the identity in Equation~\eqref{eq:sampling-identity} with the perfect squares as the mesh, the case $k=2$ of Corollary~\ref{cor:power-sampling}. The band shows how far $G(y)$ moves from $(y/u)G(u)$ between consecutive squares, and relative to the oscillation of $G$ it narrows across the window, from about a tenth at its start to about a hundredth at its end. This narrowing reflects the factor $x^{-\kappa}$, with $\kappa=1/2$, in the proof of Lemma~\ref{lem:sparse-sampling}.

\section{The accounting inequality}\label{sec:accounting}

\begin{figure}[t]
\centering
\includegraphics{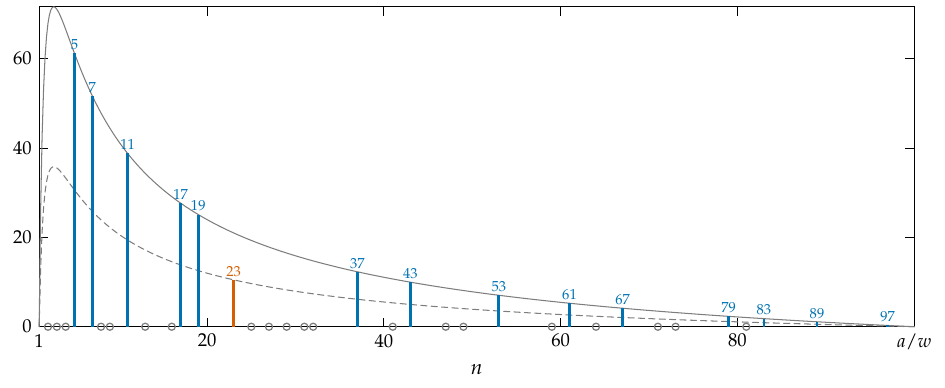}
\caption{The terms on the left of Equation~\eqref{eq:accounting-identity} for the character of $\mathbb Q(\sqrt{-23})$, with $a=100$ and $w=1$, at the inert primes (blue) and the ramified prime $23$ (orange). Open circles mark the prime powers that do not contribute. The solid curve is the height of the term of an inert prime at each $n$, and the dashed curve is half of it.}
\label{fig:accounting}
\end{figure}

Alp\"oge's inequality compares a weighted sum over prime powers with its logarithmic main term. For a single weight $a$ and a positive parameter $w$, called a node, the ratio $a/w$ gives the upper limit of the sum. Take
$a\ge w>0$. Let $\chi$ be the quadratic character of an imaginary
quadratic field. Put $\lambda_1=L'(1,\chi)/L(1,\chi)$ and
\[
  G_\chi(y)=\sum_{n\le y}\Lambda(n)\chi(n)(y/n-1)+\lambda_1 y
  \qquad(y\ge1).
\]
Write $r_+=\max\{r,0\}$. At $y=a/w$, the definition of $G$ in
Equation~\eqref{eq:prime-sum} gives
\begin{equation}\label{eq:accounting-identity}
\begin{aligned}
  \sum_{n\ge1}\Lambda(n)(1-\chi(n))(a/n-w)_+
    &=a\bigl(\log(a/w)-1-\gamma+\lambda_1\bigr)\\
    &\quad+w\bigl(G(a/w)-G_\chi(a/w)\bigr).
\end{aligned}
\end{equation}
For a prime $p$ that stays prime in the quadratic field (an inert prime), the factor $1-\chi(p^i)$ equals two for odd $i$
and zero for even $i$. At split primes the factor vanishes, and at ramified primes it equals one. Figure~\ref{fig:accounting} shows the resulting terms for the character of $\mathbb Q(\sqrt{-23})$, where the split primes and the squares of inert primes drop out. Their sum equals the right side of Equation~\eqref{eq:accounting-identity}, with $\lambda_1=L'(1,\chi)/L(1,\chi)$ for that character.

Let $T$ and $\Phi$ be nonempty finite sets, put $f=|\Phi|$, and let
$m\ge1$ be an integer. For each $t\in T$ fix a weight $a_t>0$.
For each $1\le j\le m$ fix nodes $w_{j\rho}>0$ indexed by $\rho\in\Phi$.
Write
\[
  A=\sum_{t\in T}a_t,\qquad
  \log\bar w_j=\frac1f\sum_{\rho\in\Phi}\log w_{j\rho}.
\]
For $\lambda_1\in\mathbb R$ put
\begin{equation}\label{eq:account-main}
  \mathcal M=\sum_{j=1}^m\sum_{t\in T}
    a_t\bigl(\log(a_t/\bar w_j)-1-\gamma+\lambda_1\bigr).
\end{equation}
The positive number $\bar w_j$ is the geometric mean of the nodes for index $j$.

\begin{proposition}[\lean{JustRH.accounting}]\label{prop:accounting}
Let $W$ be a nonempty finite set. Give each $u\in W$ a weight $d_u>0$
and write $\langle X\rangle=\sum_u d_u X_u/\sum_u d_u$.
Fix $v>0$ and $g\in\mathbb R$, and put
\[
  \log\Omega=\gamma+\log(\pi/v)-\lambda_1,\qquad
  H_\Omega=m\sum_{t\in T}a_t\bigl(\log(a_t/\Omega)-1\bigr).
\]
Let $S,\Gamma,\mathcal L,\mu^C$ be real. For each $u\in W$ let $T_u>0$
and let $\mu^M_u,\mu^N_u,h_u,E_u$ be real. Suppose that
$e_1,\ldots,e_7\ge0$ satisfy the following inequalities, with each
indexed inequality holding for every $u\in W$.
\begin{align}
  S &\le \Gamma+e_1, \label{eq:acct-gain}\\
  \mu^M_u+\Gamma+\mathcal L-E_u &\le \mu^N_u+e_2,
    \label{eq:acct-source}\\
  \langle\mu^N-h\rangle &\le \mu^C+e_3, \label{eq:acct-mean}\\
  \mu^C+h_u-\mathcal L &\le H_\Omega-A\log T_u+e_4,
    \label{eq:acct-height}\\
  E_u &\le mAg+e_5, \label{eq:acct-local}\\
  \log T_u &\ge \sum_{j=1}^m\log(\bar w_j v/\pi)+mg-e_6,
    \label{eq:acct-prime}\\
  \mu^M_u &\ge -e_7. \label{eq:acct-base}
\end{align}
Then the excess $D=S-\mathcal M$ satisfies
\begin{equation}\label{eq:account-excess}
  D\le e_1+e_2+e_3+e_4+e_5+Ae_6+e_7.
\end{equation}
\end{proposition}

\begin{proof}
Average Equation~\eqref{eq:acct-source} and use Equation~\eqref{eq:acct-base}. Splitting
$\mu^N_u=(\mu^N_u-h_u)+h_u$ gives
\begin{align*}
  \Gamma
  &\le \langle\mu^N-h\rangle+\langle h+E\rangle-\mathcal L+e_2+e_7\\
  &\le \mu^C+\langle h\rangle-\mathcal L+\langle E\rangle+e_2+e_3+e_7
\end{align*}
by Equation~\eqref{eq:acct-mean}. The first three terms on the last line form
the mean of the left side of Equation~\eqref{eq:acct-height}, and averaging Equation~\eqref{eq:acct-height} over $u$ gives
\[
  \Gamma\le H_\Omega+\big\langle E_u-A\log T_u\big\rangle_u
    +e_2+e_3+e_4+e_7.
\]
Since $A>0$, subtracting $A$ times the lower bound
in Equation~\eqref{eq:acct-prime} from the upper bound in Equation~\eqref{eq:acct-local} cancels
$mAg$ for each $u$ and gives
\[
  E_u-A\log T_u
  \le -A\sum_{j=1}^m\log(\bar w_j v/\pi)+e_5+Ae_6.
\]
The definition of $\Omega$ gives $-\log\Omega-\log(v/\pi)=-\gamma+\lambda_1$,
so that
\[
  H_\Omega-A\sum_{j=1}^m\log(\bar w_j v/\pi)=\mathcal M.
\]
Equation~\eqref{eq:acct-gain} now gives Equation~\eqref{eq:account-excess}.
\end{proof}

In the construction of \citet[\S15.1]{adriazola-grh}, $j$ numbers the successive theta lifts and $t$ indexes the weights at the top of the chain. Fix a shift $u_0$ of the nodes. For this shift the construction gives a finite family of period maps $B_u\colon N_u\to R^\vee$ and corresponding primes $T_u$. In Proposition~\ref{prop:accounting}, $u$ labels a member of that family and $R^\vee$ denotes the dual of the lattice $R$. Take
\[
  d_u=\operatorname{rk}N_u,\qquad
  \mu^N_u=\mu(N_u),\qquad
  \mu^M_u=\mu(M_u),\qquad
  \mu^C=\mu(R^\vee).
\]
Here $M_u$ is the base lattice for index $u$. For each lattice $L$, $\mu(L)$ denotes its slope, twice its normalized Arakelov degree divided by its rank in the convention of \citet[\S15.1]{adriazola-grh}. The height bound $h_u$ for $B_u$ occurs in
both Equations~\eqref{eq:acct-mean} and~\eqref{eq:acct-height}.
The number $\Gamma$ sums the net divisibility gains at inert primes.

Take $\chi=\chi_{-d}$ for the auxiliary quadratic field of discriminant
$-d$, and use its $\lambda_1$ in Equation~\eqref{eq:account-main}.
If $S_{jt}$ denotes the contribution of the pair $(j,t)$ to the
sum over prime powers for $u_0$, then $S=\sum_{j,t}S_{jt}$ and Equation~\eqref{eq:account-excess} bounds the excess
\[
  D_{u_0}=\sum_{j,t}\left[
    S_{jt}-a_t\bigl(\log(a_t/\bar w_j)-1-\gamma+\lambda_1\bigr)
  \right].
\]
The nodes in $S_{jt}$ and in $\bar w_j$ must come from the same shift
and the same chain. To use Equation~\eqref{eq:account-excess} on a window, the
arithmetic construction must realize the seven inequalities of Proposition~\ref{prop:accounting} together
and bound their total error uniformly throughout the window.

\section{The auxiliary field}\label{sec:auxiliary-field}

We choose two imaginary quadratic fields for a whole interval $[U,U^J]$. At each point $x$ a third field gives a cyclic group $H$ whose order depends on $x$. Summing over $H$ leaves four character sums. The two quadratic fields determine three of them, and the trivial character gives $G$.

\subsection{The field and its primes}

Let $q,d$ be distinct primes with
\[
  q\equiv3\pmod 8,\qquad d\equiv7\pmod{16},\qquad d\equiv-1\pmod q.
\]
For $\ell=q,d$ write $\chi_{-\ell}$ for the primitive quadratic
character of $\mathbb Q(\sqrt{-\ell})$. Its value at $a$ is the
Legendre symbol $(a/\ell)$. For $e\ge1$ put $n=2^e$, $M=4n$ and
$\zeta_M=\exp(2\pi i/M)$. Set
\[
  K_e=\mathbb Q(\zeta_M+\zeta_M^{-1}),\qquad
  E=K_e(\sqrt{-d},\sqrt{-q}),\qquad
  H=(\mathbb Z/M\mathbb Z)^\times/\{\pm1\}.
\]

We call a totally imaginary quadratic extension of a totally real field a \emph{CM field}.

\begin{proposition}\label{prop:aux-field}
The group $H$ is cyclic of order $n$. The field $E$ is a CM field with
maximal real subfield $K_e(\sqrt{dq})$ and Galois group
\[
  \mathcal G=(\mathbb Z/2\mathbb Z)^2\times H.
\]
In coordinates $(i,j,h)$ the actions on $\sqrt{-d}$ and $\sqrt{-q}$
have signs $(-1)^i$ and $(-1)^j$, respectively. Complex conjugation
is $c=(1,1,0)$.
\end{proposition}

\begin{proof}
The units congruent to $1$ modulo $4$ represent $H$ bijectively.
There are $n$ such units, and $5$ generates them, since
$v_2(5^{2^r}-1)=r+2$ for $r\ge0$, by successive squaring.
In $\mathbb Q(\zeta_{Mqd})$ the Chinese remainder theorem gives
independent actions at $M,d,q$. On the first factor the kernel of
restriction to $K_e$ is $\{\pm1\}$. On each odd factor the kernel
of the Legendre symbol is the subgroup of squares. Taking the three quotients gives $\mathcal G$, with the Legendre symbols giving the two signs. Conjugation fixes $K_e$ and
negates both square roots. Its fixed field $K_e(\sqrt{dq})$ is totally
real and has index two in $E$.
\end{proof}

Fix an embedding of $E$ in $\mathbb C$ and identify its embeddings with
$\mathcal G$. Exactly one of $g,c+g$ fixes $\sqrt{-d}$. The embeddings
that fix $\sqrt{-d}$ therefore form a \emph{CM type}, a choice of one embedding from each conjugate pair,
\begin{equation}\label{eq:cm-type}
  \Phi=\{(0,j,h)\},\qquad f=|\Phi|=2n.
\end{equation}
We write the group law additively. For $t\in H$, the translation
\begin{equation}\label{eq:translation}
  p_t(1,j,h)=(0,j+1,h+t)
\end{equation}
matches the complementary type with $\Phi$. In
Proposition~\ref{prop:accounting} the nodes run over this $\Phi$,
$v=\tfrac12|\operatorname{disc}(E)|^{1/(4n)}$, and
$\lambda_1=L'(1,\chi_{-d})/L(1,\chi_{-d})$.

Write $\widehat{\mathcal G}$ for the group of characters $\psi\colon\mathcal G\to\mathbb C^\times$. Pull $\psi$ back to $(\mathbb Z/Mqd\mathbb Z)^\times$ and let $\chi_\psi$ be the primitive Dirichlet character inducing that pullback. The modulus of this primitive character is the conductor of $\chi_\psi$. Fix a prime of $E$ above $p$. Its inertia group $I_p$ consists of the automorphisms preserving that prime and acting trivially on its residue field. Choose $\sigma_p$ above the Frobenius class, which acts on the residue field by $z\mapsto z^p$. For $k\ge1$ character orthogonality gives
\begin{equation}\label{eq:field-frobenius}
  \frac{1}{4n}\sum_{\psi\in\widehat{\mathcal G}}
       \overline{\psi(g)}\,\chi_\psi(p^k)
  =\frac{\mathbf 1_{\{g\in k\sigma_p+I_p\}}}{|I_p|}.
\end{equation}
Indeed, averaging $\psi$ on $k\sigma_p+I_p$ gives $\psi(k\sigma_p)$
if $\psi$ is trivial on inertia and zero otherwise. These values are
exactly $\chi_\psi(p^k)$, including the value zero when $p$ divides the conductor of $\chi_\psi$.
Fourier inversion gives Equation~\eqref{eq:field-frobenius}.

For $p\nmid Mqd$ the Frobenius is $(i,j,[p])$, where
$(-1)^i=\chi_{-d}(p)$ and $(-1)^j=\chi_{-q}(p)$.
Thus $k\sigma_p$ lies outside $\Phi$ precisely when $p$ is inert in
$\mathbb Q(\sqrt{-d})$ and $k$ is odd. Both $2$ and $q$ split in that
quadratic field, since $-d\equiv1$ modulo $8$ and modulo $q$.
Their Frobenius cosets lie in $\Phi$ for every power. At $d$, only
$\mathbb Q(\sqrt{-d})$ ramifies among the three defining factors of
$E$, so $I_d=\{0,(1,0,0)\}$. Each coset $k\sigma_d+I_d$ has one
element outside $\Phi$, of mass $1/2$ in Equation~\eqref{eq:field-frobenius}.

\begin{figure}[t]
\centering
\includegraphics{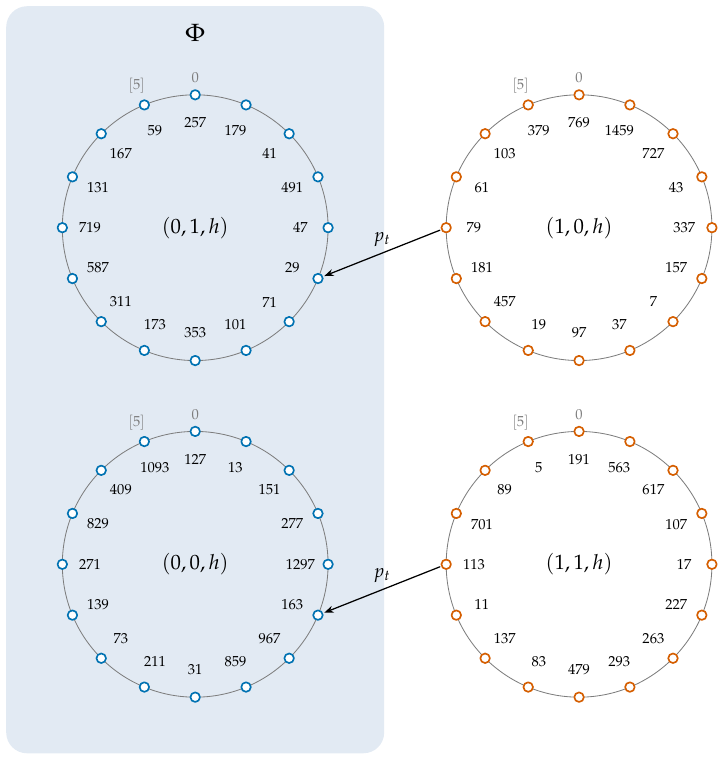}
\caption{The Galois group $\mathcal G$ of Proposition~\ref{prop:aux-field} for $q=3$, $d=23$ and $n=16$. Each ring holds the elements $(i,j,h)$ with $i,j$ fixed, and $h$ runs counterclockwise through the powers of $[5]$ from $0$. The shaded rings form the CM type $\Phi$ of Equation~\eqref{eq:cm-type}, the number at each element is the least prime with that Frobenius, and the arrows show the translation of Equation~\eqref{eq:translation} for $t=[5^{7}]$.}
\label{fig:galois}
\end{figure}

Figure~\ref{fig:galois} draws $\mathcal G$ for $q=3$, $d=23$ and $n=16$, the smallest primes with these congruences and the case $e=4$. The primes on the two rings outside $\Phi$ are inert in $\mathbb Q(\sqrt{-23})$, since a Frobenius $(i,j,[p])$ has $(-1)^i=\chi_{-23}(p)$. The translation $p_t$ of Equation~\eqref{eq:translation} sends each of these rings onto a ring of $\Phi$.

\subsection{The four characters}

For each nonprincipal primitive character $\eta$ put
\[
  G_\eta(y)=\sum_{r\le y}\Lambda(r)\eta(r)(y/r-1)
               +y\,\frac{L'(1,\eta)}{L(1,\eta)},\qquad y\ge1.
\]
Set $G_1=G$, the smoothed prime sum of Equation~\eqref{eq:prime-sum}, and take the inverse Fourier transform
\[
  F_y(g)=\frac{1}{4n}\sum_{\psi\in\widehat{\mathcal G}}
                   \overline{\psi(g)}\,G_{\chi_\psi}(y).
\]
Summing over the elements $(1,0,h)$ with $h\in H$ gives
\begin{equation}\label{eq:field-projection}
  4\sum_{h\in H} F_y(1,0,h)
   =G(y)+G_{\chi_{-q}}(y)-G_{\chi_{-d}}(y)
      -G_{\chi_{-q}\chi_{-d}}(y).
\end{equation}
Indeed, the sum over $h$ vanishes unless $\psi$ is trivial on $H$.
The four remaining characters are $\chi_{-d}^a\chi_{-q}^b$ with
$a,b\in\{0,1\}$, where exponent zero omits the factor. Their values at
$(1,0,0)$ are $(-1)^a$. The sum over $H$ contributes $n$ in each case.

\subsection{Choice on a power window}

\begin{proposition}\label{prop:field-window}
Fix $0<\varepsilon<1/52$ and $J>1$. For every sufficiently large
$U$, one can choose distinct primes $q,d$ with $q\equiv3\pmod 8$, $d\equiv7\pmod{16}$ and $d\equiv-1\pmod q$ so that
\begin{equation}\label{eq:field-window-bound}
  |G_\eta(y)|\le y^{1/2+\varepsilon}\quad(U\le y\le U^J),\qquad
  \eta\in\{\chi_{-q},\chi_{-d},\chi_{-q}\chi_{-d}\}.
\end{equation}
For each $x\in[U,U^J]$ let $n$ be the least power of two at least
$x^{2+8\varepsilon}$, and form $E$ with these same primes. Then
\begin{equation}\label{eq:field-large-arguments}
  \max_{\psi\in\widehat{\mathcal G}}\frac{|G_{\chi_\psi}(y)|}{y}
    \le \exp(-x^{\varepsilon/8})
    \qquad\bigl(y\ge\tfrac13\exp(x^{\varepsilon/3})\bigr).
\end{equation}
\end{proposition}

\begin{proof}
Put $z=U^{\varepsilon/5}$, $z'=z\log^2 U$ and $X=U^J$.
We use the two prime families of the selection argument
\citep[\S5]{adriazola-grh}, with the following choices of primes.
That argument rests on the prime number theorem for Dirichlet characters
with the zero-free region of de la Vall\'ee Poussin~\citep{delavalleepoussin1899},
\citep[Theorem~5.27]{ik}, on Page's theorem on exceptional zeros~\citep{page},
and on Gallagher's estimate for primes in progressions to large
moduli~\citep[Theorem~7]{gallagher}, which uses Siegel's theorem~\citep{siegel1935}.
\[
  \frac{z}{2J^2}<\log q\le\frac{z}{J^2},\quad q\equiv3\pmod8,
  \qquad
  \frac{z'}2<\log d\le z',\quad d\equiv8q-1\pmod{16q}.
\]
The second congruence gives $d\equiv7\pmod{16}$ and $d\equiv-1\pmod q$.
To apply the mean-square and twist estimates at $X$ in the second
family we need $\tfrac14\log^2 X\,\log(16q)\le z'$.
Since $\log X=J\log U$ and $\log(16q)\le\log16+z/J^2$,
the inequality holds for sufficiently large $U$.

We recall how the selection works over the whole window. For a character
$\eta$ write $\Theta_\eta(n)=\sum_{r\le n}\Lambda(r)\eta(r)$ and put
\[
  W_\eta=\sum_{\lfloor U\rfloor\le n\le\lfloor X\rfloor}
               \frac{|\Theta_\eta(n)|^2}{n^2}.
\]
Between consecutive integers the derivative of $G_\eta(y)/y$ is
$\Theta_\eta(\lfloor y\rfloor)/y^2$. Integration from $y$ to $X$
and Cauchy--Schwarz bound the variation by
$W_\eta^{1/2}(\sum_{n\ge\lfloor y\rfloor}n^{-2})^{1/2}$.
Thus $W_\eta\le U^{2\varepsilon}/64$ and
$|G_\eta(X)|\le X^{1/2+\varepsilon}/4$ imply
Equation~\eqref{eq:field-window-bound} for that character at every $y$.

First select $q$ for $\chi_{-q}$. With this $q$ fixed, select $d$
for both $\chi_{-d}$ and $\chi_{-q}\chi_{-d}$.
In each family apply Alp\"oge's estimates for character sums~\citep{alpoge-archive} at $X$ with exponent $\varepsilon/J$.
The mean-square estimate for the smoothed sum at $X$, together with the
tail estimate on the zero-free box, bounds $|G_\eta(X)|$.
Applying the mean-square argument to the coefficients
$\Lambda(r)\mathbf 1_{r\le n}$ and summing with weights $n^{-2}$
bounds the family mean of $W_\eta$. In the second family, Markov's
inequality excludes at most one eighth of the primes for each of the
two sums and each of the two characters. Montgomery's zero-density estimate~\citep[Theorem~12.2]{montgomerytopics}
excludes fewer than half of the primes for the required real twists.
Hence some $d$ satisfies all the bounds. In the first family the two
mean-square bounds each exclude at most one quarter of the primes,
and the zero-density estimate again excludes fewer than half.
For each of the three quadratic characters, its twists by real primitive
characters of conductor dividing $8$ do not have a real zero in $(1-1/400,1)$.

Every real character of $H$ factors through reduction modulo $8$,
since $[5]$ generates $H$ and its image modulo $8$ has order two.
Thus the zero exclusion applies to every real $\chi_\psi$ whose
conductor is divisible by $q$ or $d$. The other real nonprincipal
characters have conductor dividing $8$. Their nonvanishing at $1$ and the exclusion for conductors divisible by $q$ or $d$ give a common $c_*>0$ for which every real nonprincipal $L(s,\chi_\psi)$ is nonzero on $(1-c_*,1)$.

Write $t=\log y$ and $L=\log(Mqd)$. Each conductor divides $Mqd$.
The large-argument estimate \citep[Proposition~5.3 and the following
paragraph]{adriazola-grh}, including its principal-character case,
now gives, with an absolute $c>0$,
\[
  \frac{|G_{\chi_\psi}(y)|}{y}
  \ll L^5\exp\!\bigl(-c\min\{t/L,\sqrt t\}\bigr)
  \qquad(y\ge2).
\]
Since $U\le x$ and $n<2x^{2+8\varepsilon}$, we have
$L\ll x^{\varepsilon/5}\log^2 x$. In the range of
Equation~\eqref{eq:field-large-arguments}, $t\ge\tfrac12 x^{\varepsilon/3}$ for
large $U$. Consequently
\[
  t/L\gg x^{2\varepsilon/15}/\log^2 x,\qquad
  \sqrt t\gg x^{\varepsilon/6}.
\]
Both exponents $2/15$ and $1/6$ exceed $1/8$, so the exponential
dominates $L^5$ and gives Equation~\eqref{eq:field-large-arguments} in its stated range.
\end{proof}

\begin{figure}[t]
\centering
\includegraphics{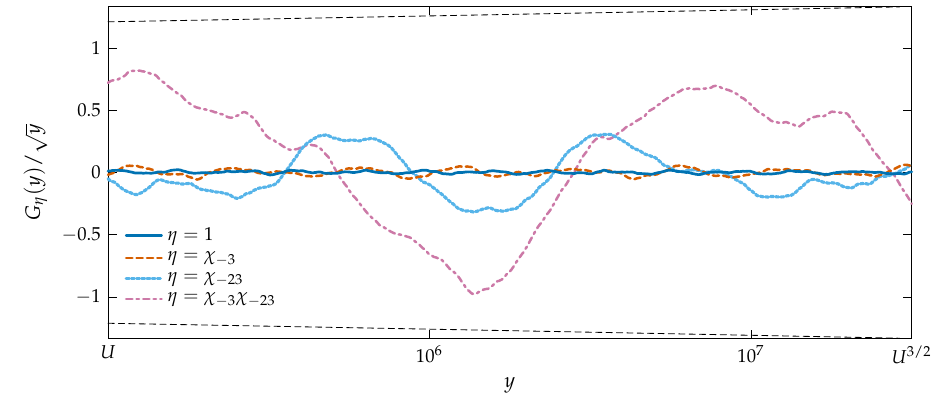}
\caption{The four sums on the right of Equation~\eqref{eq:field-projection}, divided by $\sqrt y$, for $q=3$ and $d=23$ on the window $U\le y\le U^{3/2}$ with $U=10^{5}$. The legend gives the character $\eta$ of each sum $G_\eta$, with $G_1=G$, and the dashed curves are the bound $\pm y^{\varepsilon}$ of Equation~\eqref{eq:field-window-bound} with $\varepsilon=1/60$.}
\label{fig:characters}
\end{figure}

At the scale $x$, Equations~\eqref{eq:field-projection} and~\eqref{eq:field-window-bound} give
\[
  \left|4\sum_{h\in H}F_x(1,0,h)-G(x)\right|
     \le 3x^{1/2+\varepsilon}.
\]
We use this inequality to bound $G(x)$ through the sum over $h\in H$, with an error of the size that the Riemann hypothesis allows. Figure~\ref{fig:characters} shows the four sums of Equation~\eqref{eq:field-projection} for the smallest primes with our congruences, $q=3$ and $d=23$, where the three character sums stay inside the bound of Equation~\eqref{eq:field-window-bound} and $G$ stays far below it. Proposition~\ref{prop:field-window} works with much larger primes, and in Section~\ref{sec:weights} we choose weights for which the excess at a single shift equals the sum over $h\in H$ up to $o(1)$.

\section{Choosing the weights for one shift}\label{sec:weights}

For a subset $T_2$ of the cyclic group $H$, a shift $s$ gives the translate $T_2+s=\{h+s:h\in T_2\}$. Our choice of weight indices $T$ makes the counts $|T\cap(T_2+s)|$ nearly equal for all $s$. With these counts, the excess at any one shift gives the sum over $h$ in Equation~\eqref{eq:field-projection}.

\subsection{Counts on translates}

Fix $0<\varepsilon<1/52$ and use the field at $x$ from
Proposition~\ref{prop:field-window}. Fix the set $T_2\subset H$ of
indices before choosing the weight indices $T\subset H$. Below, a translate of $T_2$ specifies which embeddings have nodes near the scale $b=\exp(x^\varepsilon)$. The counting argument uses the size bound $N_2=|T_2|\ge n x^{-\varepsilon}$ and does not use any other property of $T_2$.
The construction in \citep[Proposition~5.17]{adriazola-grh} gives
such a set. Write
\[
  \delta_2=N_2/n,\qquad p=x^{-\varepsilon/8},\qquad
  N_T=|T|,\qquad C_s=|T\cap(T_2+s)|.
\]

\begin{lemma}\label{lem:weight-count}
For sufficiently large $x$ there is a set $T$ with
$pn/2\le N_T\le 2pn$ and
\begin{equation}\label{eq:weight-count}
   \max_{s\in H}\left|\frac{C_s}{N_T\delta_2}-1\right|\le4\kappa,
   \qquad \kappa=\left(\frac{12\log n}{pN_2}\right)^{1/2}.
\end{equation}
\end{lemma}

\begin{proof}
Include each $t\in H$ independently with probability $p$. For fixed
$s$, the count $C_s$ has binomial law with mean $\mu=pN_2$.
Since $\mu\ge x^{2+55\varepsilon/8}$, we have $\kappa\le1/2$ for
large $x$. The Chernoff bound gives
\[
  \Pr\!\left(\max_{s\in H}|C_s-\mu|>\kappa\mu\right)
  \le 2n\exp(-\kappa^2\mu/3)=2n^{-3}.
\]
Each $t\in T$ occurs in $N_2$ translates, so
$n^{-1}\sum_s C_s=N_T\delta_2$. On the complementary event both
$C_s$ and $N_T\delta_2$ lie in $[(1-\kappa)\mu,(1+\kappa)\mu]$.
Since $\mu=pn\delta_2$, the bounds on $N_T\delta_2$ give $pn/2\le N_T\le 2pn$. The two quantities in the interval differ by at most $2\kappa\mu$. Dividing by $N_T\delta_2\ge(1-\kappa)\mu$ gives Equation~\eqref{eq:weight-count} for every shift $s$.
\end{proof}

\subsection{The excess at one shift}

Put $b=\exp(x^\varepsilon)$, $Z=\exp(x^{\varepsilon/3})$ and
$\omega=\exp(-x^{\varepsilon/8})$. Here a place denotes an embedding in $\Phi$. For $u_0\in H$ call the places
$(0,1,s)$ with $s\in T_2+u_0$ thick and all other places in $\Phi$
thin. Let $m\ge1$ and write $w_j(\rho)>0$ for the nodes at this shift,
$1\le j\le m$. Assume
\begin{equation}\label{eq:weight-ranges}
  |a_t/b-x|\le x^{-1},\qquad
  \begin{cases}
    b\le w_j(\rho)\le b(1+x^{-2}) & \text{at thick places},\\
    w_j(\rho)\le 2xb/Z & \text{at thin places}.
  \end{cases}
\end{equation}
The numerical ranges in \citep[Theorem~A(i) and Proposition~5.16]{adriazola-grh} give Equation~\eqref{eq:weight-ranges}.

\begin{proposition}\label{prop:one-shift}
Take $T$ as in Lemma~\ref{lem:weight-count} and put
$Q=N_Tmb\delta_2/2$. For any shift $u_0$ and weights and nodes
satisfying Equation~\eqref{eq:weight-ranges}, the excess of
\S\ref{sec:accounting} satisfies
\begin{equation}\label{eq:one-shift}
  \frac{D_{u_0}}{Q}=4\sum_{h\in H}F_x(1,0,h)+o(1).
\end{equation}
For fixed $\varepsilon$ and window exponent $J$, the error tends to
zero uniformly in these choices as $x\to\infty$.
\end{proposition}

\begin{proof}
Write $K_y(g)=F_y(g)/y$. For $r=p^k$, let $\mu_r(g)$ be the mass at $g$ of the uniform distribution on $k\sigma_p+I_p$, as in Equation~\eqref{eq:field-frobenius}. From the
definition of $F_y$,
\[
  K_y(g)=c_g-\frac{\log y}{4n}
     +\sum_{r\ \mathrm{prime\ power}}\Lambda(r)\mu_r(g)
          \left(\frac1r-\frac1y\right)_+ ,
\]
where $c_g$ collects the terms independent of $y$. Conjugate
characters pair in $F_y$, so $K_y$ is real. Put
$\|K_y\|_1=\sum_{g\in\mathcal G}|K_y(g)|$. Between consecutive
integers, $\sum_g\mu_r(g)=1$ and Chebyshev's bound~\citep{chebyshev} give
\begin{equation}\label{eq:K-derivative}
  \|K'_y\|_1\le\frac1y+\frac1{y^2}\sum_{r\le y}\Lambda(r)
    \ll \frac1y.
\end{equation}
Each summand is continuous at $y=r$. Integration from $x$ to $Z$
with Equation~\eqref{eq:field-large-arguments} at $Z$ gives
\begin{equation}\label{eq:weight-variation}
  \|K_x\|_1\ll 4n\omega+\log(Z/x)\ll 1+\log Z.
\end{equation}

For $g\notin\Phi$ put $y_{jtg}=a_t/w_j(p_tg)$. The finite-place sum
in \S\ref{sec:accounting} gives the identity
\begin{equation}\label{eq:weight-excess}
  D_{u_0}=2\sum_{j,t}a_t\sum_{g\notin\Phi}K_{y_{jtg}}(g).
\end{equation}
\hypertarget{paper-one-sjt}{}For each $j,t$, define
\[
   S_{jt}=2\sum_{g\notin\Phi}\ \sum_{r\ \mathrm{prime\ power}}
        \Lambda(r)\mu_r(g)\bigl(a_t/r-w_j(p_tg)\bigr)_+ .
\]
Proposition~3.3 of the longer reconstruction~\citep{adriazola-grh} identifies this prime-power sum with the finite-place contribution of the arithmetic chain. The map $p_t$ sends the complement of $\Phi$ bijectively onto $\Phi$,
so the logarithms contribute $-a_t\log(a_t/\bar w_j)$ for each $j,t$.
Summing the characters over that complement gives $f$ for the trivial
character, $-f$ for $\chi_{-d}$ and zero for the others.
Thus $2\sum_{g\notin\Phi}c_g=1+\gamma-\lambda_1$, as in
Equation~\eqref{eq:account-main}.

At a thin place $y_{jtg}\ge Z/3$ and hence
$|K_{y_{jtg}}(g)|\le\omega$ by Equation~\eqref{eq:field-large-arguments}.
At a thick place $y_{jtg}$ lies in $I=[x-2/x,x+2/x]$ by
Equation~\eqref{eq:weight-ranges}. For fixed $j,t$, Equation~\eqref{eq:K-derivative} gives
\[
 \sum_{p_tg\ \mathrm{thick}}
   |K_{y_{jtg}}(g)-K_x(g)|
 \le \int_I\|K'_v\|_1\,dv\ll x^{-2}.
\]
Discard the thin terms in Equation~\eqref{eq:weight-excess} and replace
$a_t K_{y_{jtg}}(g)$ at the thick places by $bxK_x(g)=bF_x(g)$.
After division by $Q$, the total error is
\[
  \ll \delta_2^{-1}\bigl(fx\omega+x^{-1}
                      +x^{-1}\|K_x\|_1\bigr)=o(1)
\]
by Equation~\eqref{eq:weight-variation} and $\delta_2\ge x^{-\varepsilon}$.

Now $p_t(1,i,h)=(0,i+1,h+t)$ is thick just when $i=0$ and
$t\in T_2+u_0-h$. The thick terms therefore give
\[
  \frac{D_{u_0}}{Q}
    =4\sum_{h\in H}\frac{C_{u_0-h}}{N_T\delta_2}F_x(1,0,h)+o(1).
\]
Replacing each ratio by $1$ costs at most $16\kappa x\|K_x\|_1$.
Since $pN_2\ge x^{2+55\varepsilon/8}$ and $\log Z=x^{\varepsilon/3}$,
Equation~\eqref{eq:weight-variation} gives $\kappa x\|K_x\|_1=o(1)$.
\end{proof}

Equations~\eqref{eq:field-projection}, \eqref{eq:field-window-bound}
and~\eqref{eq:one-shift} give
\[
  G(x)\le \frac{D_{u_0}}{Q}+3x^{1/2+\varepsilon}+o(1).
\]
To bound $D_{u_0}$ by Proposition~\ref{prop:accounting}, the arithmetic
construction must establish all seven inequalities of Proposition~\ref{prop:accounting} for this $T$ and one
shift $u_0$ with the weights and nodes in Equation~\eqref{eq:weight-ranges}.

\section{The arithmetic bound and the Riemann hypothesis}\label{sec:arithmetic-bound}

Proposition~\ref{prop:one-shift} gives an upper bound for the smoothed prime sum $G$ of Equation~\eqref{eq:prime-sum} once we divide the excess $D_{u_0}$ by $Q$ and apply the three estimates in Equation~\eqref{eq:field-window-bound}. We now specify how large an excess Lemma~\ref{lem:sparse-sampling} allows at each mesh point.
At a point $x$ put $a=xb$ and keep $Q=N_Tmb\delta_2/2$ from
\S\ref{sec:weights}. Let $m$ and $k$ be positive integers. In the arithmetic construction, $m$ counts the theta lifts in a chain and $k$ is the positive index of the first Hermitian space in the chain, the dimension of a maximal subspace on which its form is positive definite. The rank choices in
\citep[Proposition~5.15]{adriazola-grh} satisfy
\begin{equation}\label{eq:arithmetic-ranks}
  x^{1/2-\varepsilon}\le m\le x^{1/2+\varepsilon/2},
  \qquad xm\le k.
\end{equation}
Write
\begin{equation}\label{eq:arithmetic-B}
  \mathcal B=N_Ta\left(1+\frac{m^2}{k}\right)+2nm^2bx^\varepsilon .
\end{equation}

We call a pair of distinct primes $q,d$ with $q\equiv3\pmod8$, $d\equiv7\pmod{16}$ and $d\equiv-1\pmod q$ \emph{admissible} on a window $[U,U^J]$ if the estimates in Equations~\eqref{eq:field-window-bound} and~\eqref{eq:field-large-arguments} hold in their stated ranges on that window. A \emph{mesh} on $[Y,Y^{3/2}]$ with constants $K>0$ and $0<\kappa<1$ is a finite set of points $Y=x_0<\cdots<x_\nu=Y^{3/2}$ with $x_{i+1}-x_i\le Kx_i^{1-\kappa}$ for $0\le i<\nu$. We choose the pair of primes and the mesh once for each window.

For an admissible pair and a point $x$ of its window, take $n$ to be the least power of two at least $x^{2+8\varepsilon}$, as in Proposition~\ref{prop:field-window}. We call \emph{admissible data at $x$} a choice of positive integers $m,k$ satisfying Equation~\eqref{eq:arithmetic-ranks}, a set $T_2$ with $N_2\ge nx^{-\varepsilon}$, a weight set $T$ satisfying the size and translate bounds of Lemma~\ref{lem:weight-count}, a shift $u_0\in H$, and weights $(a_t)_{t\in T}$ and nodes satisfying Equation~\eqref{eq:weight-ranges}. For such data the excess is $D_{u_0}=\sum_{j,t} S_{jt}-\mathcal M$, where \S\ref{sec:weights} defines each $S_{jt}$ by the \hyperlink{paper-one-sjt}{sum over prime powers} and Equation~\eqref{eq:account-main} defines $\mathcal M$.

\begin{framed}
\begin{hypothesis}[One-shift arithmetic]\label{hyp:one-shift-arithmetic}
For arbitrarily small $0<\varepsilon<1/52$ there are constants $J\ge3/2$, $K>0$ and $0<\kappa_\varepsilon<1$ with the following property. For arbitrarily large real $Y$, some window $[U,U^J]$ containing $[Y,Y^{3/2}]$ has an admissible pair of primes, and some mesh on $[Y,Y^{3/2}]$ with constants $K$ and $\kappa_\varepsilon$ has admissible data at each of its points $x$ with
\begin{equation}\label{eq:arithmetic-bound}
  D_{u_0}\le x^{5\varepsilon}\mathcal B ,
\end{equation}
where $\mathcal B$ is given by Equation~\eqref{eq:arithmetic-B}.
\end{hypothesis}
\end{framed}

For each $\varepsilon$ we choose $J,K,\kappa_\varepsilon$ before choosing any windows. We choose $q,d$ once per window and may choose the sets, the integers $m,k$ and the shift separately at each mesh point. The arithmetic construction proves Equation~\eqref{eq:arithmetic-bound} through Proposition~\ref{prop:accounting}, by establishing Equations~\eqref{eq:acct-gain}--\eqref{eq:acct-base} on a single chain of theta lifts with the chosen weights and nodes, with errors $e_1,\dots,e_7$ that satisfy
\[
  e_1+e_2+e_3+e_4+e_5+A e_6+e_7\le x^{5\varepsilon}\mathcal B,
  \qquad A=\sum_{t\in T}a_t .
\]

\begin{theorem}\label{thm:arithmetic-rh}
Hypothesis~\ref{hyp:one-shift-arithmetic} implies the Riemann hypothesis.
\end{theorem}

\begin{proof}
Fix an $\varepsilon$ from Hypothesis~\ref{hyp:one-shift-arithmetic} and write
$\theta=1/2+8\varepsilon<1$. At a mesh point, division by $Q$ gives
\[
  \frac{\mathcal B}{Q}
   =\frac{2x}{\delta_2}\left(\frac1m+\frac m k\right)
     +\frac{4nm x^\varepsilon}{N_T\delta_2}.
\]
Since $\delta_2\ge x^{-\varepsilon}$ and $n/N_T\le2x^{\varepsilon/8}$,
Equation~\eqref{eq:arithmetic-ranks} bounds the right side by
\[
  2x^{1/2+2\varepsilon}+2x^\varepsilon
  +8x^{1/2+21\varepsilon/8}\ll x^{1/2+3\varepsilon}.
\]
By Equations~\eqref{eq:one-shift}, \eqref{eq:field-projection} and~\eqref{eq:field-window-bound}, the chosen shift therefore gives
\[
  G(x)\le\frac{D_{u_0}}{Q}+3x^{1/2+\varepsilon}+o(1)
       \ll_{\varepsilon} x^\theta .
\]
Here Equation~\eqref{eq:arithmetic-bound} and the bound on $\mathcal B/Q$ bound $D_{u_0}/Q$, and
Proposition~\ref{prop:one-shift} bounds the error uniformly on the mesh.

The bound on $G(x)$ at the mesh points has one implied constant for all the chosen
windows. Lemma~\ref{lem:sparse-sampling}, with $\lambda=3/2$ and
$\kappa=\kappa_\varepsilon$, now excludes zeros of $\zeta$ in
$\operatorname{Re}s>1/2+8\varepsilon$. Hypothesis~\ref{hyp:one-shift-arithmetic} admits
arbitrarily small $\varepsilon$, so every nontrivial zero $\rho$
satisfies $\operatorname{Re}\rho\le1/2$. The functional equation makes $1-\rho$ a nontrivial zero as well, so
$\operatorname{Re}(1-\rho)\le1/2$, that is, $\operatorname{Re}\rho\ge1/2$, and hence $\operatorname{Re}\rho=1/2$.
\end{proof}

\begin{remark}[Converse]\label{rem:converse}
The Riemann hypothesis implies Hypothesis~\ref{hyp:one-shift-arithmetic}, and with Theorem~\ref{thm:arithmetic-rh} the two statements are equivalent. To see this, fix $0<\varepsilon<1/52$ and put $J=3/2$, $K=1$ and $\kappa_\varepsilon=1/2$. For every sufficiently large $Y$, Proposition~\ref{prop:field-window} with $U=Y$ gives an admissible pair of primes on $[Y,Y^{3/2}]$, and the points $x_{i+1}=\min\{x_i+\sqrt{x_i},\,Y^{3/2}\}$, starting from $x_0=Y$, form a mesh with these constants. At a mesh point $x$ we take $m=\lceil x^{1/2-\varepsilon}\rceil$, $k=\lceil xm\rceil$, $T_2=H$, a set $T$ from Lemma~\ref{lem:weight-count}, the shift $u_0=0$, the weights $a_t=xb$, and the nodes $w_j(\rho)=b$ at the thick places and $w_j(\rho)=xb/Z$ at the thin places. These choices are admissible data at $x$ once $Y$ is large.

For these data $\delta_2=1$, and Equations~\eqref{eq:one-shift} and~\eqref{eq:field-projection} give
\[
  \frac{D_{u_0}}{Q}
   =G(x)+G_{\chi_{-q}}(x)-G_{\chi_{-d}}(x)-G_{\chi_{-q}\chi_{-d}}(x)+o(1).
\]
Under the Riemann hypothesis, Equation~\eqref{eq:G-RH-bound} bounds $G(x)$ by $\log2\pi+c_0\sqrt x$, and Equation~\eqref{eq:field-window-bound} bounds each of the three character sums by $x^{1/2+\varepsilon}$ in absolute value, which gives $D_{u_0}/Q\le4x^{1/2+\varepsilon}$ for large $x$. Since $m\le x^{1/2+\varepsilon/2}$, the first term of $\mathcal B/Q$ in the proof of Theorem~\ref{thm:arithmetic-rh} gives
\[
  x^{5\varepsilon}\,\frac{\mathcal B}{Q}\ge x^{5\varepsilon}\,\frac{2x}{m}
   \ge2x^{1/2+9\varepsilon/2},
\]
which exceeds $4x^{1/2+\varepsilon}$ for large $x$, and Equation~\eqref{eq:arithmetic-bound} follows.

This converse uses the prime sums that define $D_{u_0}$ and does not use the theta lifts. Hypothesis~\ref{hyp:one-shift-arithmetic} therefore restates the Riemann hypothesis in the quantities that Alp\"oge's construction bounds, and a proof of Equation~\eqref{eq:arithmetic-bound} through the seven inequalities of Proposition~\ref{prop:accounting} is the arithmetic half of his argument.
\end{remark}

\section*{Acknowledgments}
Many people improved this paper through public issues and pull requests on the author's GitHub repository for the reconstruction~\citep{adriazola-justrh}. GitHub user \texttt{erythrofr} proposed the sparse-sampling argument of Lemma~\ref{lem:sparse-sampling} in issue~\href{https://github.com/jimjamzola/RH-Alpoge-Reconstruction/issues/30}{30}, corrected the definition of the sums $G_\eta$ in the introduction in pull request~\href{https://github.com/jimjamzola/RH-Alpoge-Reconstruction/pull/33}{33}, and raised questions on the arithmetic half of the argument in issues \href{https://github.com/jimjamzola/RH-Alpoge-Reconstruction/issues/2}{2}, \href{https://github.com/jimjamzola/RH-Alpoge-Reconstruction/issues/5}{5}, \href{https://github.com/jimjamzola/RH-Alpoge-Reconstruction/issues/16}{16}, \href{https://github.com/jimjamzola/RH-Alpoge-Reconstruction/issues/29}{29} and \href{https://github.com/jimjamzola/RH-Alpoge-Reconstruction/issues/34}{34}. GitHub user \texttt{b00merwang} (Brandon Wang) incorporated the sparse-sampling argument in pull request~\href{https://github.com/jimjamzola/RH-Alpoge-Reconstruction/pull/37}{37} and reviewed and merged most of the contributions below. GitHub user \texttt{pnikacevic} shortened the proof of the window criterion so that one bound on the tails of the gamma kernel controls both ends of the window, as in Lemma~\ref{thm:exponential-tails} (pull request~\href{https://github.com/jimjamzola/RH-Alpoge-Reconstruction/pull/4}{4}). GitHub user \texttt{D3m0sthene5} recorded the Lean corollary behind Remark~\ref{rem:source-trace} in pull request~\href{https://github.com/jimjamzola/RH-Alpoge-Reconstruction/pull/39}{39} and checked the literature ledger in issue~\href{https://github.com/jimjamzola/RH-Alpoge-Reconstruction/issues/41}{41} and pull request~\href{https://github.com/jimjamzola/RH-Alpoge-Reconstruction/pull/42}{42}. GitHub user \texttt{a-ratz} identified the original Lean revision and corrected declaration names in issue~\href{https://github.com/jimjamzola/RH-Alpoge-Reconstruction/issues/3}{3}, and GitHub user \texttt{UnkieYX} checked the classical inputs on prime counts and zero estimates against the literature in pull requests \href{https://github.com/jimjamzola/RH-Alpoge-Reconstruction/pull/23}{23}--\href{https://github.com/jimjamzola/RH-Alpoge-Reconstruction/pull/27}{27}.

GitHub user \texttt{brieuc-dlf} derived several estimates of the arithmetic half in pull requests \href{https://github.com/jimjamzola/RH-Alpoge-Reconstruction/pull/22}{22}, \href{https://github.com/jimjamzola/RH-Alpoge-Reconstruction/pull/28}{28}, \href{https://github.com/jimjamzola/RH-Alpoge-Reconstruction/pull/35}{35}, \href{https://github.com/jimjamzola/RH-Alpoge-Reconstruction/pull/36}{36}, \href{https://github.com/jimjamzola/RH-Alpoge-Reconstruction/pull/40}{40}, \href{https://github.com/jimjamzola/RH-Alpoge-Reconstruction/pull/44}{44} and \href{https://github.com/jimjamzola/RH-Alpoge-Reconstruction/pull/45}{45}. Timothy Wesley Stone, Manuel Men\'endez-Gonz\'alez, GitHub users \texttt{pawlowskialex} and \texttt{danofairanks}, and Sini\v{s}a Slijep\v{c}evi\'c also contributed to the reconstruction. Charan Nadiminti reproduced the Lean verification of this paper independently from a fresh clone on a laptop with an Apple M1 chip and 16 GB of memory, and he improved the compile script so that the check runs from a fresh clone. I used Claude, GPT, Kimi and DeepSeek during the project. I thank SAIR for access to Open Math OS and Arizona State University for access to ChatGPT Edu.

\bibliographystyle{plainnat}
\bibliography{references}
\appendix
\section{Formal verification}\label{app:verification}
We verify all 13 numbered theorems, propositions, lemmas and corollaries of this paper with Lean~4.37.0-rc2 and Mathlib revision \texttt{0c200c9b}~\citep{lean4,mathlib}, in revision \texttt{a2961ca2} of the formalization~\citep{justrh-lean}. The \href{https://github.com/jimjamzola/JustRH-Lean/blob/a2961ca27047a5af607afc42a85296b28f3496ce/JustRHLean/ArithmeticBound.lean#L309}{Lean proof of Theorem~\ref{thm:arithmetic-rh}} is the declaration \lean{JustRH.arithmetic_rh}, of type
\[
  \texttt{JustRH.OneShiftArithmetic}\ \to\ \texttt{RiemannHypothesis},
\]
where \lean{JustRH.OneShiftArithmetic} states Hypothesis~\ref{hyp:one-shift-arithmetic} and the conclusion is Mathlib's statement about the nontrivial zeros of $\zeta$. The \href{https://github.com/jimjamzola/JustRH-Lean/blob/a2961ca27047a5af607afc42a85296b28f3496ce/CheckPaper1.lean}{list of declarations} pairs each numbered result with its axiom check, and the axioms behind each proof are propositional extensionality, classical choice and quotient soundness.

The Lean statement of Hypothesis~\ref{hyp:one-shift-arithmetic} follows Section~\ref{sec:arithmetic-bound}. It fixes the constants before choosing arbitrarily large windows, asks on each window for one pair of primes with both estimates of Proposition~\ref{prop:field-window}, and asks at each mesh point for a shift, weights and nodes satisfying Equations~\eqref{eq:weight-ranges} and~\eqref{eq:arithmetic-bound} for those primes. The \href{https://github.com/jimjamzola/JustRH-Lean/blob/a2961ca27047a5af607afc42a85296b28f3496ce/JustRHLean/FieldWindow.lean#L125}{proof of Proposition~\ref{prop:field-window}} chooses that pair of primes for the whole window. For Lemma~\ref{lem:sparse-sampling}, the formal proof specializes two theorems of Alp\"oge~\citep{alpoge-archive}, from revision \texttt{40e56bab} of his formalization, to the trivial character modulo one, namely \lean{zerosWindow_closed}, which counts zeros in an interval of bounded length, and \lean{explicitFormula_closed}, which gives the truncated explicit formula. With the half-integer argument, these two theorems give Equation~\eqref{eq:sampling-psi}.

Charan Nadiminti reproduced this verification independently from a fresh clone of revision \texttt{a2961ca2} on a laptop with an Apple M1 chip and 16 GB of memory. On such a laptop the standard Lake build stops with a stack overflow, so the \href{https://github.com/jimjamzola/JustRH-Lean#laptop-scale-verification-of-paper-1}{README of the formalization} compiles the modules directly, and the compilation took about 30 minutes. Anyone with an ordinary laptop can therefore check every numbered result of this paper.

\begin{figure}[!htb]
\centering
\includegraphics[width=\textwidth]{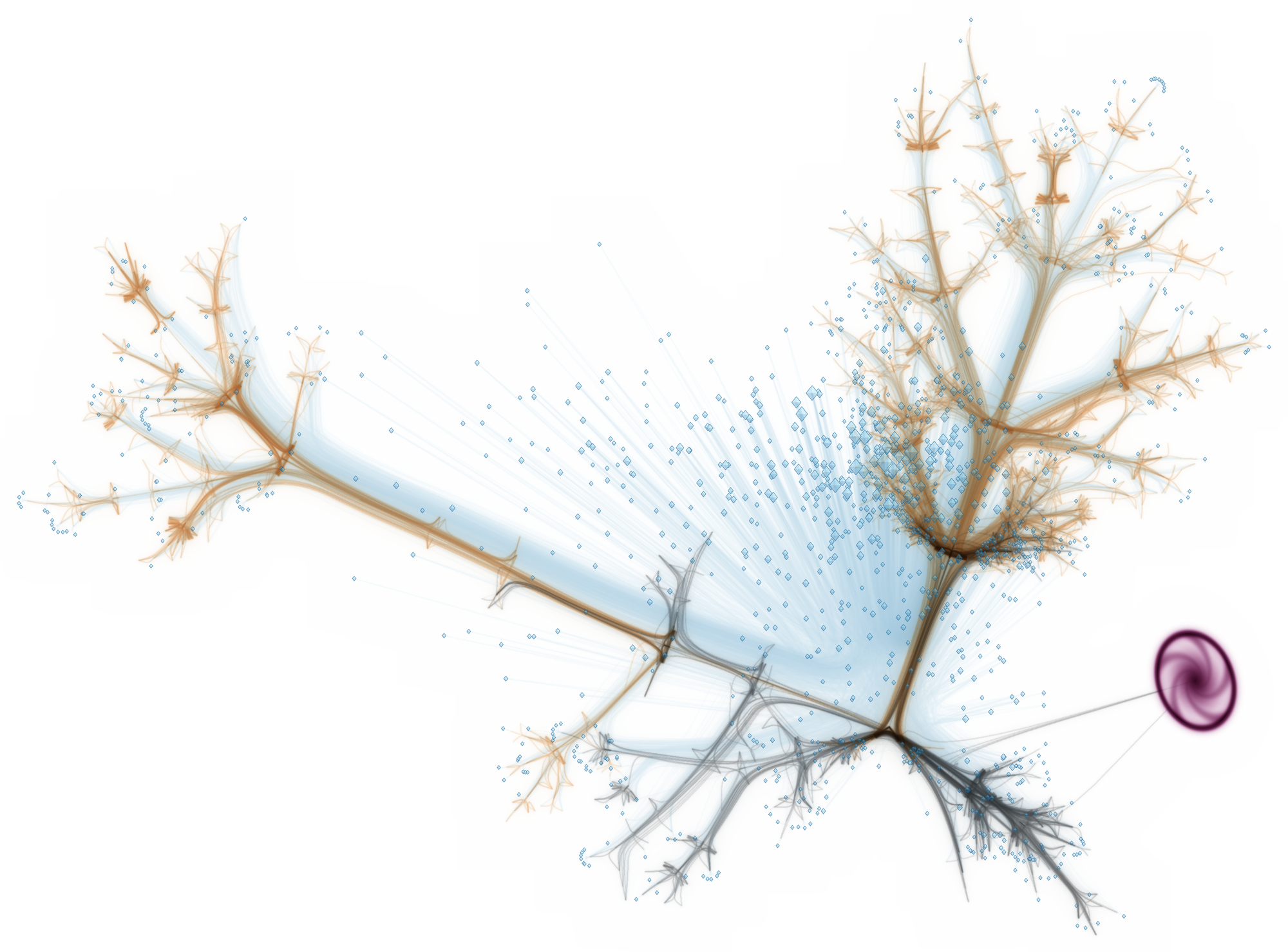}
\caption{The dependency graph of the Lean proof of this paper, drawn as its dominator tree. Dark gray branches hold the author's modules, gold branches the modules rebuilt from Alp\"oge's archive, and blue gems the theorems and lemmas of Mathlib, each sized by the number of declarations that cite it. The portal at the right marks Hypothesis~\ref{hyp:one-shift-arithmetic}, the one premise of Theorem~\ref{thm:arithmetic-rh}. We arrange the branches to fit the page, and their positions and angles do not represent anything about the proof.}
\label{fig:lean-graph}
\end{figure}

Figure~\ref{fig:lean-graph} draws this certificate as a tree. Each declaration of the formal proof grows from its immediate dominator, the nearest declaration through which every chain of uses from the numbered results to it passes, and every other use follows the tree between its ends. Of the $2067$ declarations of the project, $517$ lie in the author's modules and $1550$ in the modules rebuilt from Alp\"oge's archive, and their proofs cite $1615$ theorems and lemmas of Mathlib by name.

\end{document}